\documentclass[11pt,a4paper]{amsart}
\usepackage{iftex}
\ifPDFTeX
  \usepackage[T1]{fontenc}
  \usepackage[utf8]{inputenc}
\fi
\usepackage[a4paper,margin=25mm]{geometry}
\usepackage{amssymb,mathtools}
\usepackage{microtype}
\usepackage{enumitem}
\usepackage[nocompress]{cite}
\usepackage{xcolor}
\usepackage[colorlinks=true,allcolors=blue,pagebackref]{hyperref}

\renewcommand*{\backref}[1]{}
\renewcommand*{\backrefalt}[4]{\ifnum#1>0\relax\unskip\nobreakspace\mbox{#2}\fi}

\setlist[enumerate]{leftmargin=*,itemsep=3pt}
\setlist[enumerate,1]{label=\textup{(\alph*)}}
\setlist[enumerate,2]{label=\textup{(\roman*)}}
\numberwithin{equation}{section}
\newtheorem{theorem}{Theorem}[section]
\newtheorem{proposition}[theorem]{Proposition}
\newtheorem{lemma}[theorem]{Lemma}
\newtheorem{corollary}[theorem]{Corollary}
\theoremstyle{definition}
\newtheorem{definition}[theorem]{Definition}
\newtheorem*{definition*}{Definition}
\theoremstyle{remark}
\newtheorem{remark}[theorem]{Remark}
\newtheorem*{remark*}{Remark}

\newcommand{\R}{\mathbb R}
\newcommand{\dx}{\,dx}
\newcommand{\norm}[1]{\lVert#1\rVert}
\newcommand{\C}{\mathbb C}
\newcommand{\NA}{\mathcal N_A}

\newcommand{\Ga}{\mathcal G}
\newcommand{\PP}{\mathcal P}
\DeclareMathOperator{\id}{id}

\author[P. Guan]{Pingkang Guan}
\address{School of Mathematics, Jilin University, Changchun 130012, PR CHINA}
\email{pingkangguan24@gmail.com}

\author[B. Li]{Baihong Li}
\address{School of Mathematics, Jilin University, Changchun 130012, PR CHINA}
\email{bhlimath@zohomail.com}

\author[Y. Wei]{Yuanhong Wei}
\address{School of Mathematics \& International Institute for Mathematical Sciences, Jilin University, Changchun 130012, China}
\email{weiyuanhong@jlu.edu.cn}

\title[Logarithmic Schr\"odinger equations with vanishing magnetic potential]{Bound states for logarithmic Schr\"odinger equations with vanishing magnetic potential}

\keywords{Logarithmic Schr\"odinger equation, magnetic potential, Gausson, global compactness, bound state}
\subjclass[2020]{35A15, 35J10, 35J20, 35Q40}

\begin{document}
\begin{abstract}
We study the logarithmic Schr\"odinger equation with a magnetic potential
that vanishes at infinity. For the limiting equation, we show that every nontrivial
complex-valued solution with energy at most twice the ground-state level
is a Gausson up to translation and a constant phase shift.
This classification and a global compactness argument show that the
magnetic equation admits either a ground state or an excited state
under an explicit upper bound on the potentials.
We also give separate criteria for the existence and
nonexistence of ground states. Under the same upper bound
on the potentials,  the
existence of an excited state is established. We prove that all weak solutions obey the Gaussian decay.
\end{abstract}
\maketitle
\section{Introduction}

In this paper,   we study the stationary complex-valued logarithmic Schr\"odinger equation
\begin{equation*}\tag{\textcolor{black}{$P$}}\label{P}
 (-i\nabla+A(x))^2u+V(x)u=u\log|u|^2
 \qquad\text{in }\R^N,
\end{equation*}
where $N\geq1$, $i$ is the imaginary unit, and $u:\R^N\to\C$.
Here $A:\R^N\to\R^N$ is the magnetic vector potential and
$V:\R^N\to\R$ is the electric potential.

Equation \eqref{P} arises from standing waves for the logarithmic Schr\"odinger equation in an electromagnetic field.
For the physical motivation behind the logarithmic nonlinearity and
a discussion of Gaussian wave packets (Gaussons) in a uniform magnetic field, we refer the reader to Bialynicki-Birula and
Mycielski~\cite{BBM1976}.

For $u\in H^1(\R^N,\C)$, the negative part of the logarithmic integrand $|u|^2\log|u|^2$ may fail to be integrable.
Hence the energy functional associated with \eqref{P} is not of
class $C^1$ on this space. For $A\equiv0$, 
Cazenave~\cite{Cazenave1983} used an Orlicz space to recover the
$C^1$ regularity of the energy functional and to prove the orbital
stability.
d'Avenia~et~al.~\cite{dMS2014} used nonsmooth critical point theory
to establish the existence of infinitely many radial solutions.
For periodic coefficients, Squassina and Szulkin~\cite{SS2015}
decomposed the energy into a continuously differentiable part and a
convex lower semicontinuous part. They then used nonsmooth minimax
methods to obtain a positive ground state and infinitely many
geometrically distinct solutions.
Ji and Szulkin~\cite{JS2016} showed that a positive ground state exists
for a class of bounded potentials approaching their supremum at infinity.
Li~et~al.~\cite{LMZ2026} proved the existence of a positive ground state
under partial quadratic confinement with a periodic potential in the
unconfined directions. For further results on logarithmic Schr\"odinger equations, we refer
the reader to~\cite{Shuai2019,WangZhang2019,ZhangZhang2022,ZhangZhang2020}
and the references therein.

Related literature are also available for the case $A\not\equiv0$. Ardila~\cite{Ardila2018} adapted Cazenave's Orlicz
space approach to prove that the ground-state set is nonempty and
orbitally stable under a constant magnetic field in even dimensions.
In dimensions two and three, An~et~al.~\cite{APY2026}
proved that ground states are unique up to magnetic translations and
phase rotations for sufficiently weak constant magnetic fields. The second and the third authors established an
existence criterion for ground states of the
power-law Schr\"odinger equation in  \cite{LW2025}.
They also obtained multiple normalized solutions of the
Choquard equation with an Aharonov--Bohm potential~\cite{LW2026}.

A natural question is whether \eqref{P} admits a high-energy solution. 
For coupled systems, when $A(x)\to0$ and $V(x)\to V_\infty>0$ as $|x|\to\infty$, Shan~et~al.~\cite{SSYY2026} established
the existence of either a ground state or a high-energy solution
to the magnetic Schr\"odinger--Newton system
\begin{equation*}
	\begin{cases}
		(-i\nabla+A(x))^2u+V(x)u=\Phi u & \text{in }\R^3,\\
		-\Delta\Phi=|u|^2 & \text{in }\R^3.
	\end{cases}
\end{equation*}
Guan~et~al.~\cite{GLMW2026} proved the existence of ground states
and high-energy bound states for the magnetic Schr\"odinger--Poisson
system
\begin{equation*}
	\begin{cases}
		(-i\nabla+A(x))^2u+V(x)u+K(x)\phi u=|u|^{p-2}u & \text{in }\R^3,\\
		-\Delta\phi=K(x)|u|^2 & \text{in }\R^3,
	\end{cases}
\end{equation*}
where $4<p<6$, $K\in L^2(\R^3,\R)$, $K\geq0$ and
$K(x)\to0$ as $|x|\to\infty$.
To the best of our knowledge, the existence of bound states for \eqref{P} has not yet been investigated
for general nonzero magnetic potentials vanishing at infinity.
The aim of this paper is  to address this problem.

In this paper, we use the following assumptions:
\begin{enumerate}[leftmargin=3.4em]
	\item[$(A)$] $A\in L^\infty(\R^N,\R^N)$ and $A(x)\to0$ as $|x|\to\infty$.
	\item[$(V)$] $V\in L^\infty(\R^N,\R)$ and
	$V(x)\to V_\infty$ as $|x|\to\infty$.
\end{enumerate}
Observe that for $b<\operatorname*{ess\,inf}_{\R^N}V$ the substitution
$u=e^{b/2}v$ transforms \eqref{P} into the same equation with the
positive potential $V-b$. Without loss of generality, we may assume 
that $V>0$ a.e. in $\R^N$ and $V_\infty>0$.
We now consider 
\begin{equation*}\label{limiting-equation}\tag{$P_{\infty,\mathbb{K}}$}
	\left\{
	\begin{aligned}
		&-\Delta u+ V_\infty u= u\log |u|^2\qquad \mathrm{in}~ \mathbb{R}^N,\\
		&u\in H^1(\mathbb{R}^N,\mathbb{K}).
	\end{aligned}
	\right.
    \qquad \mathbb{K}\in\{\mathbb{R},\mathbb{C}\}.
\end{equation*}
By above assumptions,  the complex-valued problem $(P_{\infty,\mathbb{C}})$ is the limit equation of \eqref{P}. For real--valued problem $(P_{\infty,\mathbb{R}})$, the Gausson
\begin{equation*}
	\Ga(x)=e^{(N+V_\infty)/2}e^{-|x|^2/2}
\end{equation*}
is a positive solution.

Define 
\begin{equation*}
	\nabla_Au=-i\nabla u+A(x)u,
\end{equation*}
and set
\begin{equation*}
	H_A^1(\mathbb{R}^N,\mathbb{C})=\left\{u\in L^2(\mathbb{R}^N,\mathbb{C}):\nabla_Au\in L^2(\mathbb{R}^N,\mathbb{C}^N)\right\}.
\end{equation*}
To overcome the difficulty posed by logarithmic term, we introduce the Orlicz space $L^{F_1}(\mathbb{R}^N,\mathbb{C})$, see Section \ref{sec:setting}. Following the approach of Alves and da Silva~\cite{AlvesdaSilva2023},
we work with the energy spaces
\begin{equation*}
	X_A=H_A^1(\mathbb{R}^N,\mathbb{C})\cap L^{F_1}(\mathbb{R}^N,\mathbb{C}),
	\quad
	X=H^1(\mathbb{R}^N,\mathbb{C})\cap L^{F_1}(\mathbb{R}^N,\mathbb{C}).
\end{equation*}
Let $E_A$ and $E$ be the energy functionals of \eqref{P}
and $(P_{\infty,\mathbb C})$ defined as
\begin{equation*}
	E_A(u)=\frac{1}{2}\int_{\mathbb{R}^N}\left(|\nabla_A u|^2+(V(x)+1)|u|^2\right)\,dx-\frac{1}{2}\int_{\mathbb{R}^N}|u|^2\log |u|^2dx, \quad u\in X_A,
\end{equation*}
and
\begin{equation*}
	E(u)=\frac{1}{2}\int_{\mathbb{R}^N}\left(|\nabla u|^2+(V_\infty+1)|u|^2\right)\,dx-\frac{1}{2}\int_{\mathbb{R}^N}|u|^2\log |u|^2dx, \quad u\in X.
\end{equation*}
Let $m_A$ and $m$ denote the corresponding
ground-state levels.

We will show that the real and complex
limit problems have the same ground-state level, attained by
$\Ga$ in both cases. In particular,
\begin{equation*}
    m
    =E(\Ga)
    =\frac{1}{2}|\Ga|_2^2
    =\frac{1}{2}\pi^{N/2}e^{N+V_\infty}.
\end{equation*}
In a Palais--Smale sequence for \eqref{P}, each profile that escapes to infinity solves the complex limit problem and has at least the energy $m$.  The global compactness lemma (Lemma \ref{globalcompactnesslemma}) shows that at a level $c\in(m,m+m_A)$, loss of compactness can occur only through a single escaping profile of energy exactly $c$. Thus an explicit interval above $m$ free of critical values of $E$ gives an interval of compactness for the magnetic problem. One way to obtain such an interval is to establish
uniqueness of solutions near the ground-state level, up to translations and phase rotations. For a power nonlinearity, Bonheure~et~al.~\cite[Theorem~1]{BNVS2019}
established such uniqueness for sufficiently weak constant
magnetic fields. Shan~et~al.~\cite[Theorem~1.1]{SSYY2026}
obtained an analogous result for the limiting
Schr\"odinger--Newton equation. In our setting, the main difficulty lies in controlling the
phase of complex-valued solutions. Our first result classifies
all nontrivial complex-valued solutions of the limit problem
with energy at most $2m$. In particular, it shows that $m$
is an isolated critical value of $E$. 

\begin{theorem}\label{result1}
If $u\in X$ is a nontrivial weak solution of \eqref{limitproblem} satisfying
$E(u)\leq2m$, then
\[
 u=e^{i\theta}\Ga(\cdot-y)
 \qquad\text{for some~}~~\theta\in\R, y\in\R^N.
\]
In particular, $m$ is the only critical value of $E$ in $(0,2m]$.
\end{theorem}


We next show that if $A$ and $V$ are bounded, then every weak solution
of the magnetic equation \eqref{P} is H\"older continuous and satisfies
a Gaussian decay.

\begin{theorem}\label{result2}
Let $A\in L^\infty(\R^N,\R^N)$ and $V\in L^\infty(\R^N,\R)$.
If $u\in H_A^1(\R^N,\C)$ is a weak solution
of \eqref{P}, then
\[
 u\in L^\infty(\R^N,\C)\cap C^{0,\alpha}(\R^N,\C)
 \qquad\text{for every }0<\alpha<1.
\]
Moreover, for every $0<\kappa<1/2$ there exists a constant $C_\kappa>0$ such that
\begin{equation}\label{decay:gaussian}
 |u(x)|\leq C_\kappa e^{-\kappa|x|^2}\qquad \text{for every }x\in\R^N.
\end{equation}
In particular, $|u|^2\log|u|^2\in L^1(\R^N)$.
\end{theorem}

   We call a nontrivial weak solution $u\in X_A$ of \eqref{P}
   a \textit{bound state}. A bound state is called a \textit{ground state} if
   $E_A(u)=m_A$ and an \textit{excited state }if $E_A(u)>m_A$.

   By the global compactness lemma and Theorem \ref{result1},
   $E_A$ satisfies the $(\mathrm{PS})_c$ condition for every
        $c\in(0,m)\cup(m,m+m_A)$, 
   see Corollaries \ref{compact-interval1} and \ref{compact-interval2}.
   The first interval yields a ground state whenever $m_A<m$.
 If $m_A$ is not attained, then $m_A=m$, and compactness
 on $(m,2m)$ allows us to obtain an excited state by a
 minimax argument, as shown in the following theorem.

\begin{theorem}\label{result3}
Assume that $(A)$ and $(V)$ hold.  Suppose that
\begin{equation*}\tag{$M_1$}\label{M1}
 |A(x)|^2+V(x)\leq V_\infty+\log 2\qquad\text{for a.e. }x\in\mathbb{R}^N.
\end{equation*}
Then \eqref{P} has either a ground state or an excited state $u$ with $m<E_A(u)<2m$.
\end{theorem}
\begin{remark}
	When $A=0$, the proof of Theorem~\ref{result3} yields a bound
	state $u$ with $E_A(u)<2m_A$. Arguing as in the proofs of
	Lemma~\ref{Reu} and Theorem~\ref{result1}, we obtain
	$u=e^{i\theta}v$ for some $\theta\in\R$ and some positive
	solution $v$ of \eqref{P}. Thus, under \textup{(\ref*{M1})},
	Theorem~\ref{result3} extends the existence result of Feng~et~al.~\cite[Theorem~1.1]{FTZ2024} to magnetic potentials
	vanishing at infinity.
\end{remark}

It is natural to ask under what conditions \eqref{P}
admits a ground state. Our next result gives a sufficient
condition involving only the behavior of the potentials
outside a ball.

\begin{theorem}\label{result4}
    Assume that $(A)$ and $(V)$ hold. Suppose that there exists
    $R\geq0$ such that
    \begin{equation}\tag{$M_2$}\label{M2}
        \begin{gathered}
            |A(x)|^2+V(x)\leq V_\infty
            \qquad\text{for a.e. }|x|>R,\\
            \left|\{x\in\R^N: |x|>R,\ |A(x)|^2+V(x)<V_\infty\}\right|>0.
        \end{gathered}
    \end{equation}
    Then \eqref{P} has a ground state.
\end{theorem}

We next give a condition on the electric potential alone
that excludes the existence of ground states.

\begin{theorem}\label{result5}
Assume that $(A)$ and $(V)$ hold. Suppose that
\begin{equation*}\tag{$M_3$}\label{M3}
 V(x)\geq V_\infty\quad\text{for a.e. }x\in\mathbb{R}^N, \qquad V\not\equiv V_\infty.
\end{equation*}
Then $m_A=m$ and $m_A$ is not attained.
\end{theorem}

Combining Theorems~\ref{result3} and~\ref{result5},
we obtain the following existence result for excited states.

\begin{corollary}\label{result6}
    Assume that $(A)$ and $(V)$ hold. If $V\not\equiv V_\infty$ and
    \begin{equation*}
        V_\infty\leq V(x)\leq|A(x)|^2+V(x)\leq V_\infty+\log 2\qquad\text{for a.e. }x\in\mathbb{R}^N,
    \end{equation*}
    then \eqref{P} has no ground state but admits an excited state $u$ with $m<E_A(u)<2m$.
\end{corollary}

The rest of the paper is organized as follows.
Section~\ref{sec:setting} presents the variational framework and
preliminary results. Section~\ref{sec:isolation} classifies
low-energy solutions of the limit problem.
Section~\ref{sec:compactness} establishes a global compactness lemma.
Finally, the existence of bound states is studied in Section~\ref{sec:high}.

\noindent\textbf{Notation.} Throughout this paper, we use the
following notations.
\begin{itemize}
    \item $a\lesssim b$ means that $a\leq Cb$ for some positive
    constant $C$. The constant may vary from line to line and is
    independent of the sequence index unless otherwise stated.

    \item For $r>0$ and $y\in\mathbb{R}^N$, we write
    $B_r(y)=\{x\in\mathbb{R}^N:|x-y|<r\}$ and $B_r=B_r(0)$.
    For a measurable set $D$, $|D|$ denotes its Lebesgue measure.

    \item For $1\leq p\leq\infty$, $|u|_p$ denotes the $L^p$ norm
    on $\mathbb R^N$ unless another domain is specified.

    \item For $\mathbb{K}\in\{\mathbb{R},\mathbb{C}\}$, we write
   \begin{equation*}
        H^1(\mathbb{R}^N,\mathbb{K})
       =\{u\in L^2(\mathbb{R}^N,\mathbb{K}):
            \nabla u\in L^2(\mathbb{R}^N,\mathbb{K}^N)\}.
  \end{equation*}
    On this space we use the equivalent norm
   \begin{equation*}
         \Vert u\Vert
        =\left(\int_{\mathbb{R}^N}
            \left(|\nabla u|^2+V_\infty|u|^2\right)\,dx
        \right)^{1/2}.
    \end{equation*}

    \item For $s\in\mathbb{R}$, $s^+=\max\{s,0\}$ denotes its
    positive part.

    \item $X^*$ and $X_A^*$ denote the real duals of $X$
    and $X_A$, respectively.

    \item For a Banach space $S$, $o_S(1)$ denotes a term whose
     norm in $S$ tends to zero as $n\to\infty$.
\end{itemize}


\section{Preliminaries}\label{sec:setting}

\subsection{Variational setting}

We use an Orlicz space to define the energy functional and establish its $C^1$-regularity. We first recall some facts about Orlicz spaces from~\cite{RaoRen1991}.
\begin{definition}
	A continuous function $\Phi:\mathbb{R}\to [0,\infty)$ is an $N$-function if it satisfies the following conditions.
	\begin{enumerate}
		\item$\Phi$ is convex; 
		\item $\Phi$ is an even function;
		\item $\Phi(t)=0\iff t=0$;
		\item $\lim\limits_{t\to0}\Phi(t)/t=0$ and $\lim\limits_{t\to\infty}\Phi(t)/t=\infty$.
	\end{enumerate}
\end{definition}
We say that an $N$-function $\Phi$ satisfies the global $\Delta_2$-condition, denoted by $\Phi \in (\Delta_2)$, if there exists $k>0$ such that
\begin{align*}
	\Phi(2t)\leq k\Phi(t)\qquad\text{for all }t\geq0.
\end{align*}
The conjugate function $\widetilde{\Phi}$ of $\Phi$ is defined by
\begin{align*}
	\widetilde{\Phi}(s):=\sup_{t\geq0}\{st-\Phi(t)\},\qquad s\geq0.
\end{align*}
The function $\widetilde{\Phi}$ is also an $N$-function, and $\widetilde{\widetilde{\Phi}}=\Phi$.

Young’s inequality reads
\begin{equation*}
    ab\leq \Phi(a)+\widetilde{\Phi}(b)
\qquad\text{for all }a,b\geq0,
\end{equation*}
with equality when $b=\Phi'(a)$.

For an open set $\Omega\subset\mathbb{R}^N$, the Orlicz space associated with an $N$-function $\Phi$ is defined by
\begin{equation*}
	L^{\Phi}(\Omega,\mathbb{C}):=\left\{u\in L^1_{\operatorname{loc}}(\Omega,\mathbb{C}):\int_{\Omega}\Phi\left(\frac{|u|}{\rho}\right)\,dx<\infty \text{ for some }\rho>0\right\}.
\end{equation*}
It is a Banach space endowed with the Luxemburg norm
\begin{align*}
	\Vert u\Vert_{\Phi}:=\inf\left\{\rho>0:\int_{\Omega}\Phi\left(\frac{|u|}{\rho}\right)\,dx\leq1\right\}.
\end{align*}
If $\Phi, \widetilde{\Phi} \in (\Delta_2)$, then $L^{\Phi}(\Omega,\mathbb{C})$ is reflexive and separable. Furthermore, the $\Delta_2$-condition for $\Phi$ implies that
\begin{align*}
	L^{\Phi}(\Omega,\mathbb{C})=\left\{u\in L^1_{\operatorname{loc}}(\Omega,\mathbb{C}):\int_{\Omega}\Phi\left({|u|}\right)\,dx<\infty\right\}
\end{align*}
and that
\begin{align*}
	u_n\to u\text{ in }L^{\Phi}(\Omega,\mathbb{C})\iff\int_{\Omega}\Phi(|u_n-u|)\,dx\to0.
\end{align*}

For $f\in L^{\Phi}(\Omega,\mathbb{C})$ and $g\in L^{\widetilde {\Phi}}(\Omega,\mathbb{C})$, the Orlicz-H\"older inequality reads
\begin{equation*}
    \int_{\Omega}|f(x)||g(x)|\,dx\leq 2\Vert f\Vert_{\Phi}\Vert g\Vert_{\widetilde{\Phi}}.
\end{equation*}

Let $\Phi$ be an $N$-function of class $C^1$. A sufficient condition for $\Phi,\widetilde{\Phi}\in(\Delta_2)$ is that
\begin{equation}\label{enoughcondition}
	1<l\leq\frac{\Phi'(t)t}{\Phi(t)}\leq m<\infty,\qquad t\neq0.
\end{equation}
Under this condition, setting
\begin{align*}
	\xi_0(t):=\min\{t^l,t^m\},\qquad\xi_1(t):=\max\{t^l,t^m\},\qquad t\geq0,
\end{align*}
we have
\begin{equation}\label{intergalfinite}
	\xi_0(\left\|u\right\|_\Phi)\leq\int_{\Omega}\Phi(|u|)\,dx\leq\xi_1(\left\|u\right\|_\Phi)\qquad\text{for all } u\in L^\Phi(\Omega,\mathbb{C}).
\end{equation}
We decompose the logarithmic term as
\begin{equation*}
     F_2(s)-F_1(s)=\frac{1}{2}s^2\log s^2,\qquad s\in\mathbb{R},
\end{equation*}
where $F_1$, $F_2$ are given by
\begin{equation*}
    F_1(s):=
\begin{cases}
0, & s=0,\\
-\dfrac12s^2\log s^2, & 0<|s|<\delta,\\
-\dfrac12s^2(\log\delta^2+3)+2\delta|s|-\dfrac{\delta^2}{2},
& |s|\geq\delta,
\end{cases}
\end{equation*}
and
\begin{equation*}
    F_2(s):=
\begin{cases}
0, & |s|<\delta,\\
\dfrac12s^2\log\!\left(\dfrac{s^2}{\delta^2}\right)
+2\delta|s|-\dfrac32s^2-\dfrac{\delta^2}{2},
& |s|\geq\delta,
\end{cases}
\end{equation*}
with $0<\delta<e^{-3/2}$. The functions $F_1$ and $F_2$ satisfy the following properties.
\begin{enumerate}
		\item[$(H_1)$] $F_1$ is an even function with $F_1'(s)s \geq 0$ and $F_1 \geq 0$ for all $s\in\mathbb{R}$. Moreover, $F_1 \in C^1(\mathbb{R}, \mathbb{R})$ and it is also convex in $(0, e^{-3/2})$.
		\item[$(H_2)$] $F_2 \in C^1(\mathbb{R}, \mathbb{R}) \cap C^2((\delta, \infty), \mathbb{R})$ and for any $p \in (2, 2^*)$, there exists $C_p > 0$ such that
			\begin{equation*}
			    	|F_2'(s)| \leq C_p |s|^{p-1}, \qquad s\in \mathbb{R}.
			\end{equation*}
		\end{enumerate}
        
\begin{lemma}[\cite{AlvesdaSilva2023}]\label{Delta2}
	The function $F_1$ is an $N$-function. Moreover, $F_1, \widetilde{F}_1\in (\Delta_2)$ and there exists $l\in(1,2)$ such that
	\begin{equation}\label{l}
	   1<l\leq\frac{F_1'(s)s}{F_1(s)}\leq2\qquad\text{for all } s>0.
	\end{equation}
\end{lemma}

For $i=1,2$ and $z\in\mathbb{C}$, define
\begin{equation*}
   G_i(z):=
   \begin{cases}
       F_i'(|z|)\dfrac{z}{|z|},\quad &z\neq0,\\
       0,\quad&z=0,
   \end{cases}
\end{equation*}
Since $F_i(0)=F_i'(0)=0$, the map is continuous at zero.

\begin{lemma}\label{operator'scontinuous}
   The Nemytskii operator $u\mapsto G_1(u)$ is continuous from $L^{F_1}(\mathbb{R}^N,\mathbb{C})$
    to $L^{\widetilde{F}_1}(\mathbb{R}^N,\mathbb{C})$.
\end{lemma}
\begin{proof}
    By \eqref{l}, we have $|G_1(z)|\leq F_1'(|z|)$ for all $z\in\mathbb{C}$.
    It then follows from Young's equality that
    \begin{equation}\label{f1(u)indualspace}
        \widetilde{F}_1(|G_1(z)|)\leq\widetilde{F}_1(F_1'(|z|))=|z|F_1'(|z|)-F_1(|z|)\leq F_1(|z|).
    \end{equation}
    Since $F_1\in(\Delta_2)$, for every $u\in L^{F_1}(\mathbb{R}^N,\mathbb{C})$ we have
    \begin{equation*}
          \int_{\mathbb{R}^N}
        \widetilde{F}_1(|G_1(u)|)\,dx
        \leq\int_{\mathbb{R}^N}F_1(|u|)\,dx
        <\infty.
    \end{equation*}
    Thus, $G_1(u)\in L^{\widetilde{F}_1}(\mathbb{R}^N,\mathbb{C})$.

    Let $u_n\to u$ in $L^{F_1}(\mathbb{R}^N,\mathbb{C})$.
    Passing to a subsequence if necessary (still denoted by $u_n$), we may assume that
    \begin{equation*}
        u_n\to u\quad\text{a.e. in }\mathbb{R}^N
        \quad\text{and}\quad
        \sum_{n=1}^{\infty}\Vert u_n-u\Vert_{F_1}\leq\sum_{n=1}^{\infty}\frac{1}{2^n}<\infty.
    \end{equation*}
    Set $h_k:=|u|+\sum_{n=1}^{k}|u_n-u|$. By the triangle inequality,
    \begin{equation*}
        \Vert h_k\Vert_{F_1}
        \leq\Vert u\Vert_{F_1}+\sum_{n=1}^{\infty}\Vert u_n-u\Vert_{F_1}<\infty.
    \end{equation*}
    Since $h_k\uparrow h:=|u|+\sum_{n=1}^{\infty}|u_n-u|$, Fatou's lemma yields
    \begin{equation*}
        \int_{\mathbb{R}^N}F_1(h)\,dx
        \leq\liminf_{k\to\infty}\int_{\mathbb{R}^N}F_1(h_k)\,dx<\infty.
    \end{equation*}
    Thus $h\in L^{F_1}(\mathbb{R}^N,\mathbb{C})$, with $|u_n|,|u|\leq h$ almost everywhere in $\R^N$.
    By convexity, the $\Delta_2$-condition for $\widetilde{F}_1$, and \eqref{f1(u)indualspace},
    \begin{align*}
        \widetilde{F}_1(|G_1(u_n)-G_1(u)|)
        &\leq\widetilde{F}_1(|G_1(u_n)|+|G_1(u)|)\\
        &\leq\frac{1}{2}\left(\widetilde{F}_1(2|G_1(u_n)|)+\widetilde{F}_1(2|G_1(u)|)\right)\\
        &\lesssim\widetilde{F}_1(|G_1(u_n)|)+\widetilde{F}_1(|G_1(u)|)\\
        &\lesssim F_1(|u_n|)+F_1(|u|)\lesssim F_1(h).
    \end{align*}
    Noting that $F_1(h)\in L^1(\mathbb{R}^N,\mathbb{C})$
    and that $G_1$ is continuous, we deduce from the
    dominated convergence theorem that
    \begin{equation*}
        \lim_{n\to\infty}
        \int_{\mathbb{R}^N}
        \widetilde{F}_1(|G_1(u_n)-G_1(u)|)\,dx=0.
    \end{equation*}
    Using again the $\Delta_2$-condition for
    $\widetilde{F}_1$, we conclude that
    \begin{equation*}
        \Vert G_1(u_n)-G_1(u)\Vert_{\widetilde{F}_1}\to0.
    \end{equation*}
    This completes the proof.
\end{proof}

Define 
	\begin{equation*}
	    \nabla_Au:=-i\nabla u+A(x)u,
	\end{equation*}
	and set
	\begin{equation*}
	H_A^1(\mathbb{R}^N,\mathbb{C}):=\left\{u\in L^2(\mathbb{R}^N,\mathbb{C}):\nabla_Au\in L^2(\mathbb{R}^N,\mathbb{C}^N)\right\}
	\end{equation*}
	We equip this space with the real inner product
	\begin{equation*}
		\langle u,v\rangle_A:=\operatorname{Re}\left(\int_{\mathbb{R}^N}(\nabla_Au\cdot\overline{\nabla_Av}+V(x)u\overline{v})dx\right)
	\end{equation*}
	and the associated norm
	\begin{equation*}
		\|u\|_A:=\left(\int_{\mathbb{R}^N}\left(|\nabla_Au|^2+V(x)|u|^2\right)dx\right)^{\frac{1}{2}}.
	\end{equation*}
	  For every $u\in H_A^1(\R^N,\C)$, the diamagnetic inequality gives
	\begin{equation}\label{diamagnetic}
		|\nabla|u||\leq|\nabla_Au|\qquad\mathrm{a.e.~in}~\mathbb{R}^N.
	\end{equation}
	Therefore, $|u|\in H^1(\mathbb{R}^N,\mathbb{R)}$. 
    
    Since $V(x)\to V_\infty>0$ as $|x|\to\infty$, we can choose $R>0$ such that $V(x)\geq V_\infty/2$ for a.e. $x\in\mathbb{R}^N\setminus B_R$. Applying the Poincar\'e inequality on $B_{2R}$ with the average of $|u|$ over $B_{2R}\setminus B_R$, we obtain
    \begin{equation*}
        \int_{B_R}|u|^2\,dx
        \lesssim\int_{B_{2R}}\left|\nabla |u|\right|^2\,dx
        +\int_{B_{2R}\setminus B_R}|u|^2\,dx.
    \end{equation*}
    Moreover,
    \begin{equation*}
        \int_{\mathbb{R}^N\setminus B_R}|u|^2\,dx
        \leq\frac{2}{V_\infty}\int_{\mathbb{R}^N\setminus B_R}V(x)|u|^2\,dx.
    \end{equation*}
    Combining these estimates with the diamagnetic inequality yields
    \begin{equation*}
        |u|_2^2
        \lesssim\Vert u\Vert_A^2.
    \end{equation*}
    Since $V\in L^\infty(\mathbb{R}^N)$, the preceding estimate shows that $\|\cdot\|_A$ is equivalent to the standard magnetic Sobolev norm $\left(|\nabla_Au|_2^2+|u|_2^2\right)^{1/2}$. Consequently, $H_A^1(\mathbb{R}^N,\mathbb{C})$ is a real Hilbert space with respect to $\langle\cdot,\cdot\rangle_A$, and $C_c^\infty(\mathbb{R}^N,\mathbb{C})$ is dense in it by~\cite[Theorem~7.22]{LiebLoss2001}.

    Finally, applying the Sobolev embedding to $|u|$ and using the diamagnetic inequality, we obtain
    \begin{equation*}
        |u|_p
        \lesssim\left\||u|\right\|
        \leq\left(|\nabla_Au|_2^2+V_\infty|u|_2^2\right)^{1/2}
        \lesssim\Vert u\Vert_A.
    \end{equation*}
    Thus $H_A^1(\mathbb{R}^N,\mathbb{C})$ is continuously embedded in $L^p(\mathbb{R}^N,\mathbb{C})$ for $2\leq p\leq 2^*$ if $N\geq3$, for $2\leq p<\infty$ if $N=2$, and for $2\leq p\leq\infty$ if $N=1$.

    We define the energy space
    \begin{equation*}
        X_A:=H_A^1(\mathbb{R}^N,\mathbb{C})\cap L^{F_1}(\mathbb{R}^N,\mathbb{C})
    \end{equation*}
    endowed with the norm
    \begin{equation*}
        \Vert u\Vert_{X_A}:=\Vert u\Vert_A+\Vert u\Vert_{F_1}.
    \end{equation*}
    By \eqref{l}, both $F_1$ and its conjugate function $\widetilde{F}_1$ satisfy the global $\Delta_2$-condition. Consequently, $L^{F_1}(\mathbb{R}^N,\mathbb{C})$ is reflexive and its dual can be identified with $L^{\widetilde{F}_1}(\mathbb{R}^N,\mathbb{C})$. In particular, $X_A$ is a reflexive Banach space.

    The energy functional $E_A:X_A\to\mathbb{R}$ associated to \eqref{P} is
\begin{equation*}
    E_A(u):=\frac{1}{2}\int_{\mathbb{R}^N}\left(|\nabla_A u|^2+(V(x)+1)|u|^2\right)\,dx+\int_{\mathbb{R}^N}F_1(|u|)\,dx-\int_{\mathbb{R}^N}F_2(|u|)\,dx.
\end{equation*}
According to the analysis above, we deduce that $E_A$ is well-defined on $X_A$. 

\begin{lemma}\label{J'sC^1}
    The functional
    \begin{equation*}
        \mathcal{J}:X_A\to\mathbb{R},\qquad
        \mathcal{J}(u):=\int_{\mathbb{R}^N}(F_2(|u|)-F_1(|u|))\,dx
    \end{equation*}
    is of class $C^1$, with
    \begin{equation*}
        \mathcal{J}'(u)v=\operatorname{Re}\int_{\mathbb{R}^N}(G_2(u)-G_1(u))\overline{v}\,dx\qquad\text{for all }u,v\in X_A.
    \end{equation*}
\end{lemma}
\begin{proof}
    For $i=1,2$, set 
    \begin{equation*}
        \mathcal{J}_i(u):=\int_{\mathbb{R}^N}F_i(|u|)\,dx.
    \end{equation*}
    By $(H_2)$, $|G_2(z)|\leq C_p|z|^{p-1}$ for any $p\in(2,2^*)$. The Sobolev embedding into $L^p$ and the continuity of the Nemytskii map $G_2$ from $L^p$ to $L^{p/(p-1)}$ give $\mathcal{J}_2\in C^1(X_A,\mathbb{R})$ with
    \begin{equation*}
        \mathcal{J}_2'(u)v=\operatorname{Re}\int_{\mathbb{R}^N}G_2(u)\overline{v}\,dx\qquad\text{for all }u,v\in X_A.
    \end{equation*}
    It remains to show that $\mathcal{J}_1\in C^1(X_A,\mathbb{R})$. Since $F_1\in(\Delta_2)$, $\mathcal{J}_1$ is well-defined on $X_A$. For each $u\in X_A$, define
    \begin{equation*}
        T(u)v:=\operatorname{Re}\int_{\mathbb{R}^N}G_1(u)\overline{v}\,dx,\qquad v\in X_A.
    \end{equation*}
    By Orlicz-H\"older inequality,
    \begin{align*}
        |(T(u)-T(w))v|
        \leq2\Vert G_1(u)-G_1(w)\Vert_{\widetilde{F}_1}\Vert v\Vert_{F_1}\leq2\Vert G_1(u)-G_1(w)\Vert_{\widetilde{F}_1}\Vert v\Vert_{X_A}.
    \end{align*}
    As a result,
    \begin{equation*}
        \Vert T(u)-T(w)\Vert_{{X_A}^*}\leq 2\Vert G_1(u)-G_1(w)\Vert_{\widetilde{F}_1}.
    \end{equation*}
    Lemma \ref{operator'scontinuous} therefore implies that $T$ is continuous. By the fundamental theorem of calculus and Fubini’s theorem,
    \begin{align*}
        \left|\mathcal{J}_1(u+v)-\mathcal{J}_1(u)-T(u)v\right|
        &=\left|\int_{0}^{1}\left(T(u+tv)-T(u)\right)v\,dt\right|\\
        &\leq\sup_{t\in[0,1]}\Vert T(u+tv)-T(u)\Vert_{{X_A}^*}\Vert v\Vert_{X_A}\\
        &=o(\Vert v\Vert_{X_A})\qquad\text{as }\Vert v\Vert_{X_A}\to0.
    \end{align*}
    Hence $\mathcal{J}_1'=T$ and $\mathcal{J}_1\in C^1(X_A,\mathbb{R})$. The conclusion follows from $\mathcal{J}=\mathcal{J}_2-\mathcal{J}_1$.
\end{proof}

By Lemma \ref{J'sC^1}, $E_A$ is of class $C^1$ on $X_A$, and 
\begin{align*}
    E_A'(u)v&=\operatorname{Re}\left(\int_{\mathbb{R}^N}(\nabla_A u\cdot\overline{\nabla_A v}+(V(x)+1)u\overline{v})\,dx\right)+\operatorname{Re}\left(\int_{\mathbb{R}^N}G_1(u)\overline{v}\,dx\right)\\
    &\quad-\operatorname{Re}\left(\int_{\mathbb{R}^N}G_2(u)\overline{v}\,dx\right),\qquad  u, v\in X_A.
\end{align*}
Besides, one can easily verify that $E_A$ is not bounded on $X_A$, neither from above, nor from below. Hence, it is natural to consider this functional in a smaller set. Here we introduce the Nehari manifold
\begin{equation*}
    \mathcal{N}_A:=\left\{u\in X_A\setminus\{0\}:\mathcal{I}_A(u)=0\right\},
\end{equation*}
where $\mathcal{I}_A:X_A\to\mathbb{R}$ is defined by
\begin{align*}
    \mathcal{I}_A(u):&=E_A'(u)u\\
    &=\int_{\mathbb{R}^N}\left(|\nabla_A u|^2+(V(x)+1)|u|^2\right)\,dx\\
    &\quad+\int_{\mathbb{R}^N}F_1'(|u|)|u|\,dx-\int_{\mathbb{R}^N}F_2'(|u|)|u|\,dx.
\end{align*}
Thus $\mathcal{I}_A$ is of class $C^1$ on $X_A$, and $E_A(u)=1/2|u|_2^2$ on $\mathcal{N}_A$. In particular, $E_A$ is bounded below on $\mathcal{N}_A$, so we can define the ground-state  level
\begin{equation*}
    m_A:=\inf_{u\in\mathcal{N}_A}E_A(u).
\end{equation*}
The next lemma gives some properties of this set. The proof is standard, but for the purpose of completeness, we show them briefly.
\begin{lemma}\label{Nehari's properties}
	Suppose that $(A)$ and $(V)$ hold. Then
	\begin{enumerate}
		\item There exists $\rho>0$ such that $\left\|u\right\|_{X_A}\geq\rho$ for all $u\in \mathcal{N}_A$.
		\item  $\mathcal{N}_A$ is a closed $C^1$ submanifold of $X_A$.
		\item  $\mathcal{N}_A$ is a natural constraint of $E_A$;
		\item  For every $u\in X_A\setminus\{0\}$, there exists a unique $t_u>0$ such that $t_uu\in \mathcal{N}_A$ and
		\begin{equation}\label{max}
     E_A(t_uu)=\max_{t>0}E_A(tu).
		\end{equation}
        \end{enumerate}
\end{lemma}
\begin{proof}
\begin{enumerate}
    \item Fix $p\in(2,2^*)$. For each $u\in\mathcal{N}_A$, by $(H_1)$ and $(H_2)$, we have
    \begin{align*}
        |u|_p^2
        \lesssim\Vert u\Vert_A^2
        &\leq\int_{\mathbb{R}^N}\left(|\nabla_A u|^2+(V(x)+1)|u|^2\right)\,dx+\int_{\mathbb{R}^N}F_1'(|u|)|u|\,dx\\
        &=\int_{\mathbb{R}^N}F_2'(|u|)|u|\,dx
        \lesssim |u|_p^p
        \lesssim \Vert u\Vert_A^p.
    \end{align*}
	Since $p>2$ and $u\neq0$, it follows that
    \begin{equation*}
        |u|_p\gtrsim1\qquad\text{and}\qquad \Vert u\Vert_A\gtrsim1.
    \end{equation*}
    uniformly for $u\in\mathcal{N}_A$. The conclusion then follows from $\Vert u\Vert_{X_A}\geq\Vert u\Vert_A$.

    \item The set $\mathcal{I}_A^{-1}(0)=\mathcal{N}_A\cup\{0\}$ is closed in $X_A$ by continuity of $\mathcal{I}_A$.
    By (a), $0$ is isolated in $\mathcal{I}_A^{-1}(0)$, so $\mathcal{N}_A$ is closed in $X_A$.
	Moreover, for every $u\in \mathcal{N}_A$, we have
	\begin{equation}\label{G'below0}
		\mathcal{I}_A'(u)u=2E_A'(u)u-2\int_{\mathbb{R}^N}|u|^2\,dx=-2\int_{\mathbb{R}^N}|u|^2\,dx<0.
	\end{equation}
	Thus $\mathcal{I}_A'(u)$ is a nonzero real linear functional for every $u\in\mathcal{N}_A$. Since $\mathcal{I}_A$ is of class $C^1$, the implicit function theorem implies that $\mathcal{N}_A$ is a $C^1$ submanifold of $X_A$ of codimension one.
    
   \item  Let $u$ be a critical point of $E_A$ constrained in $\mathcal{N}_A$. By the Lagrange multiplier rule, there exists $\lambda\in\mathbb{R}$ such that
	\begin{align*}
		E_A'(u)=\lambda \mathcal{I}_A'(u).
	\end{align*}
	Hence,
	\begin{align*}
			E_A'(u)u=\lambda \mathcal{I}_A'(u)u=0.
	\end{align*}
	From \eqref{G'below0}, it holds that $\lambda=0$. Thus, $u$ is a critical point of $E_A$ on $X_A$.
    
	\item  Fix $u\in X_A\setminus\{0\}$, we consider the fiber mapping
	\begin{align*}
		\psi_A(t):=E_A(tu)&=\frac{t^2}{2}\left[2E_A(u)-\log t^2\int_{\mathbb{R}^N}|u|^2\,dx\right],\qquad t>0.
	\end{align*}
	Then
	\begin{align*}
		\psi_A'(t)=t\left[2E_A(u)-(1+\log t^2)\int_{\mathbb{R}^N}|u|^2\,dx\right]
		=\frac{E_A'(tu)(tu)}{t},
	\end{align*}
	which implies that
	\begin{align*}
		tu\in \mathcal{N}_A\iff \psi_A'(t)=0.
	\end{align*}
	Obviously, the equation $\psi_A'(t)=0$ has a unique positive solution $t_u$, which is the maximum point of $\psi_A$ in $(0,\infty)$. Hence, we conclude that $t_uu\in \mathcal{N}_A$ and \eqref{max} holds.\qedhere
    \end{enumerate}
\end{proof}

\subsection{Regularity and Gaussian decay}\label{sec:decay}

Zhang and Zhang~\cite[Proposition~2.3(ii)]{ZhangZhang2022} proved Gaussian decay for positive radial
solutions in the absence of a magnetic field. In dimensions two and three, An~et~al.~\cite[Theorem~1.4(ii)]{APY2026}
obtained a Gaussian upper bound for ground states in a sufficiently weak constant magnetic field.

In this subsection we assume only that $A$ and $V$ are bounded.
We first show that every weak solution $u\in H_A^1(\R^N,\C)$
of \eqref{P} is globally H\"older continuous and vanishes at infinity.
The magnetic Kato inequality then allows us to compare $|u|$ with a
Gaussian supersolution outside a large ball.

\begin{proof}[Proof of Theorem~\ref{result2}]
	Let $b=1+|V|_\infty$. Then $e^{b/2}u$ solves \eqref{P} with $V$
	replaced by $V+b\geq1$ a.e. in $\R^N$. Since this rescaling preserves all
	the asserted properties, we may assume that $V\geq1$ a.e. in $\R^N$.

	Since $u\in H_A^1(\R^N,\C)$ and $A$ is bounded, we have
	\[
	|\nabla u|_2\leq|\nabla_Au|_2+|A|_\infty|u|_2<\infty.
	\]
	Hence $u\in H^1(\R^N,\C)$. Set $f(z)=z\log|z|^2$ for $z\ne0$ and $f(0)=0$.
	Since $|f(z)|\lesssim 1+|z|^2$, we have $f(u)\in L^1_{\mathrm{loc}}(\R^N,\C)$.
	Let $\mathcal D'(\R^N,\C)$ denote the continuous dual of $C_c^\infty(\R^N,\C)$.
	Expanding \eqref{P} in this space, we obtain for any $\lambda>0$
	\[
	(\lambda-\Delta)u=h_\lambda:=i\operatorname{div}(Au)+iA\cdot\nabla u
	+(\lambda-|A|^2-V)u+f(u).
	\]
	We claim that $u\in W^{1,p}(\R^N,\C)$ for every $2<p<\infty$.
	Since $u\in H^1(\R^N,\C)$, it suffices to establish the implication
	\[
	u\in W^{1,s}(\R^N,\C)\quad\Longrightarrow\quad u\in W^{1,p}(\R^N,\C)
	\]
	whenever $2\leq s<p<\infty$ and $1/s-1/p<1/N$.
	Choose $p<q<\infty$ with $1/s-1/q<1/N$. The Sobolev embedding and
	$|f(z)|^p\lesssim |z|^s+|z|^q$ give $u,f(u)\in L^p(\R^N,\C)$.
	Let $p'=p/(p-1)$ and $s'=s/(s-1)$ be the H\"older conjugates of $p$ and $s$, respectively.
	Since $1/p'-1/s'=1/s-1/p<1/N$, the embedding $W^{1,p'}(\R^N,\C)\hookrightarrow L^{s'}(\R^N,\C)$ gives, by duality,
	\[
	A\cdot\nabla u\in L^s(\R^N,\C)\hookrightarrow W^{-1,p}(\R^N,\C).
	\]
	As $Au\in L^p(\R^N,\C^N)$ and $V$ is bounded, $h_\lambda\in W^{-1,p}(\R^N,\C)$.
	To apply Krylov's theorem~\cite[Theorem~2.8]{Krylov2007}, we first write $h_\lambda$ in the form
	$\operatorname{div}F+g$. Consider the subspace
	\[
	Y:=\{(\varphi,\nabla\varphi):\varphi\in W^{1,p'}(\R^N,\C)\}
	\subset L^{p'}(\R^N,\C^{N+1}).
	\]
	Define a linear functional $\ell$ on $Y$ by
	$\ell(\varphi,\nabla\varphi):=\langle h_\lambda,\varphi\rangle$.
	Since $h_\lambda\in W^{-1,p}(\R^N,\C)$, we have
	\[
	|\ell(\varphi,\nabla\varphi)|
	\lesssim\norm{\varphi}_{W^{1,p'}(\R^N,\C)}
	\lesssim\norm{(\varphi,\nabla\varphi)}_{L^{p'}(\R^N,\C^{N+1})}.
	\]
	Thus $\ell$ is bounded on $Y$. The Hahn--Banach theorem gives a bounded linear
	functional $\widetilde\ell$ on $L^{p'}(\R^N,\C^{N+1})$ such that
	$\widetilde\ell|_Y=\ell$. By $L^p$ duality, there exist $g\in L^p(\R^N,\C)$
	and $G\in L^p(\R^N,\C^N)$ such that
	\[
	\widetilde\ell(\psi,\eta)=\int_{\R^N}(g\psi+G\cdot\eta)\dx
	\qquad\text{for all }(\psi,\eta)\in L^{p'}(\R^N,\C^{N+1}).
	\]
	Taking $(\psi,\eta)=(\varphi,\nabla\varphi)\in Y$, we obtain
	\[
	\langle h_\lambda,\varphi\rangle
	=\ell(\varphi,\nabla\varphi)
	=\widetilde\ell(\varphi,\nabla\varphi)
	=\int_{\R^N}(g\varphi+G\cdot\nabla\varphi)\dx.
	\]
	Since $\langle\operatorname{div}G,\varphi\rangle=-\int_{\R^N}G\cdot\nabla\varphi\dx$,
	we have $h_\lambda=g-\operatorname{div}G$. Setting $F=-G$ gives the desired representation.
	For sufficiently large $\lambda$, we apply the theorem separately to the real
	and imaginary parts of $(-F,-g)$ to obtain $U\in W^{1,p}(\R^N,\C)$ satisfying
	\[
	(\Delta-\lambda)U=-\operatorname{div}F-g=(\Delta-\lambda)u.
	\]
	Taking the Fourier transform in the sense of tempered distributions gives
	$(\lambda+|\xi|^2)(\widehat U-\widehat u)=0$.
	Since $\lambda+|\xi|^2>0$, we obtain $u=U\in W^{1,p}(\R^N,\C)$.
	Starting with $s=2$ and iterating the above argument, we obtain
	$u\in W^{1,p}(\R^N,\C)$ for every $2<p<\infty$.

	For $N<p<\infty$, Morrey's embedding theorem gives
	\[
	W^{1,p}(\R^N,\C)\hookrightarrow
	L^\infty(\R^N,\C)\cap C^{0,1-N/p}(\R^N,\C).
	\]
	Given $0<\alpha<1$, choose $p>\max\{2,N/(1-\alpha)\}$.
	Since $1-N/p>\alpha$, Morrey's estimate for $|x-y|\leq1$ and the bound
	$|u(x)-u(y)|\lesssim |u|_\infty |x-y|^\alpha$ for $|x-y|>1$ yield
	\[
	u\in L^\infty(\R^N,\C)\cap C^{0,\alpha}(\R^N,\C).
	\]
	Since $u$ is uniformly continuous on $\R^N$ and belongs to $L^2(\R^N,\C)$, we have $u(x)\to0$ as $|x|\to\infty$.

	Let $H$ be the self-adjoint realization of $(-i\nabla+A)^2+V$ in $L^2(\R^N,\C)$.
	Its domain $D(H)$ consists of all $z\in H_A^1(\R^N,\C)$
	for which there exists $g\in L^2(\R^N,\C)$ such that
	\[
	\int_{\R^N}\left(\nabla_A z\cdot\overline{\nabla_A\varphi}
	+Vz\overline{\varphi}\right)\dx
	=\int_{\R^N}g\overline{\varphi}\dx
	\]
	for every $\varphi\in H_A^1(\R^N,\C)$. 

	Fix $\rho>0$ and choose a cutoff function $\chi\in C_c^\infty(\R^N,\R)$ such that
	\[
	0\leq\chi\leq1,\qquad
	\chi=1\ \text{in } B_\rho(0),\qquad
	\chi=0\ \text{on } \R^N\setminus B_{2\rho}(0).
	\]
	Since $\nabla_A(\chi u)=\chi\nabla_Au-iu\nabla\chi$, we have $\chi u\in H_A^1(\R^N,\C)$.
	By \eqref{P} and the product rule,
	\[
	\left((-i\nabla+A)^2+V\right)(\chi u)
	=\chi f(u)-2i\nabla\chi\cdot\nabla_Au-u\Delta\chi=:g_\chi
	\]
	in $\mathcal D'(\R^N,\C)$. Since $\chi f(u)$ is bounded and compactly supported
	and $\nabla_Au\in L^2(\R^N,\C^N)$, we have $g_\chi\in L^2(\R^N,\C)$.
	By the density of $C_c^\infty(\R^N,\C)$ in $H_A^1(\R^N,\C)$,
	we have $\chi u\in D(H)$ and $H(\chi u)=g_\chi$.
	In $B_\rho(0)$, we have $\chi u=u$ and $H(\chi u)=f(u)$.
	Set $v=|u|$. Applying the magnetic Kato inequality~\cite[Theorems~9.6 and~9.7]{Simon2018}
	to $\chi u$ and restricting to $B_\rho(0)$, we obtain
	\[
	-\Delta v+Vv\leq\operatorname{Re}\left(\frac{\overline{u}}{|u|}f(u)\right)
	=|u|\log|u|^2=f(v)\quad\text{in }\mathcal D'(B_\rho(0),\R),
	\]
	where both $\overline{u}/|u|$ and $|u|\log|u|^2$ are defined to be zero when $u=0$.
	Since $\rho>0$ is arbitrary, this inequality holds in $\mathcal D'(\R^N,\R)$.

	To prove \eqref{decay:gaussian}, we adapt the comparison arguments in~\cite[proof of Proposition~3.3]{ZhangZhang2020} and~\cite[Lemma~3.6]{LiuWeiZou2026}.
	Since $v(x)\to0$ as $|x|\to\infty$, we can choose $R>0$ such that
	$v(x)\leq e^{-1}$ for $|x|\geq R$. For $r=|x|\geq R$, set
	\[
	w(x)=\exp\left(-1-\frac{(r-R)^2}{2}\right).
	\]
	Then $v\leq w$ on $\partial B_R(0)$. Using $\partial_r w=-(r-R)w$ and
	$\log w^2=-2-(r-R)^2$, we obtain
	\[
	-\Delta w-f(w)=\left(3+(N-1)\frac{r-R}{r}\right)w>0\qquad(r>R).
	\]
	Set $h:=v-w$ for $|x|\geq R$. Suppose that for some $\delta>0$ the open set
	\[
	\Omega_\delta=\{x\in\R^N:|x|>R,\ h(x)>\delta\}
	\]
	is nonempty. Since $h\to0$ at infinity, $\Omega_\delta$ is bounded.
	In $\Omega_\delta$ we have $0<w<v\leq e^{-1}$. Since $V\geq0$ and
	$f'(t)=2(1+\log t)\leq0$ for $0<t\leq e^{-1}$, we obtain
	$-\Delta h\leq f(v)-f(w)\leq0$ in the sense of distributions.
	Recalling that $h$ is continuous and $h\leq0$ on $\partial B_R(0)$, we obtain
	\[
	\begin{cases}
	-\Delta h\leq0 & \text{in }\mathcal D'(\Omega_\delta,\R),\\
	h=\delta & \text{on }\partial\Omega_\delta.
	\end{cases}
	\]
	The weak maximum principle yields $h\leq\delta$ in $\Omega_\delta$,
	contrary to the definition of $\Omega_\delta$. Hence $v\leq w$ for $|x|\geq R$.
	Finally, for each $0<\kappa<1/2$ and $r=|x|\geq R$, we have
	\[
	e^{\kappa r^2}v(x)\leq e^{\kappa r^2}w(x)
	=\exp\left(-\left(\frac12-\kappa\right)r^2+Rr-1-\frac{R^2}{2}\right)
	\to0\quad\text{as }r\to\infty.
	\]
	Together with the boundedness of $v$ on $B_R(0)$, this gives
	$|u(x)|\lesssim e^{-\kappa|x|^2}$ on $\R^N$, with the implicit constant depending on $\kappa$ and $u$.
	This proves \eqref{decay:gaussian}.
	By the definition of $F_1$, we have
	$F_1(t)+t^2|\log t^2|\lesssim t^{3/2}+t^3$ for $t>0$.
	Hence \eqref{decay:gaussian} yields
	\[
	\int_{\R^N}\left(F_1(v)+v^2|\log v^2|\right)\dx
	\lesssim \int_{\R^N}\left(v^{3/2}+v^3\right)\dx<\infty.
	\]
	Thus $|u|^2\log|u|^2\in L^1(\R^N)$ and $u\in X_A$.
\end{proof}

\subsection{The limit problem and energy comparison}

We next consider the limit problem associated with \eqref{P}
\begin{equation*}\label{limitproblem}\tag{\textcolor{black}{$P_{\infty,\mathbb{C}}$}}
	\left\{
	\begin{aligned}
		&-\Delta u+ V_\infty u= u\log |u|^2\qquad \mathrm{in}~ \mathbb{R}^N,\\
		&u\in H^1(\mathbb{R}^N,\mathbb{C}).
	\end{aligned}
	\right.
\end{equation*}
We introduce the energy space
\begin{equation*}
    X:=H^1(\mathbb{R}^N,\mathbb{C})\cap L^{F_1}(\mathbb{R}^N,\mathbb{C})
\end{equation*}
with the norm
\begin{align*}
       \Vert u\Vert_{X}:=\Vert u\Vert+\Vert u\Vert_{F_1}.
\end{align*}
The associated energy functional $E: X\to\mathbb{R}$ is given by
\begin{equation*}
		E(u):=\frac{1}{2}\int_{\mathbb{R}^N}\left(|\nabla u|^2+(V_\infty+1)|u|^2\right)dx+\int_{\mathbb{R}^N} F_1(|u|)\,dx-\int_{\mathbb{R}^N} F_2(|u|)\,dx.	
	\end{equation*}
As in the magnetic case, $E$ is of class $C^1$. Setting
\begin{align*}
    \mathcal{I}(u):&=E'(u)u\\
    &=\int_{\mathbb{R}^N}\left(|\nabla u|^2+(V_\infty+1)|u|^2\right)\,dx\\
    &\quad+\int_{\mathbb{R}^N} F_1'(|u|)|u|\,dx-\int_{\mathbb{R}^N}F_2'(|u|)|u|\,dx.
\end{align*}
we define the Nehari manifold and the corresponding ground-state  level by
\begin{equation*}
    \mathcal{N}:=\left\{u\in X\setminus\{0\}:\mathcal{I}(u)=0\right\},\qquad
    m:=\inf_{u\in\mathcal{N}}E(u).
\end{equation*}

One naturally wonders whether \eqref{limitproblem} is related to the following real-valued problem
\begin{equation*}\label{limitproblemR}\tag{\textcolor{black}{$P_{\infty,\mathbb{R}}$}}
	\left\{
	\begin{aligned}
		&-\Delta u+V_\infty u=u\log |u|^2\qquad \mathrm{in}~\mathbb{R}^N,\\
		&u\in H^1(\mathbb{R}^N,\mathbb{R}).
	\end{aligned}
	\right.
\end{equation*}
The following result is a direct corollary of~\cite[Lemma~3.1]{APY2026}, which links the ground-state  levels of \eqref{limitproblem} and \eqref{limitproblemR}.

\begin{lemma}\label{thesamelevel}
\eqref{limitproblem} and \eqref{limitproblemR} have the same ground-state  level.
\end{lemma}

By~\cite[Remark~1.1]{WangZhang2019}, \cite[Proposition~1.4]{Ardila2016} and a rescaling, every positive
$C^2$ solution of \eqref{limitproblemR} vanishing at infinity is a
translate of $\mathcal{G}$.
\begin{lemma}\label{limitproblem'suniquesolution}
  The ground-state  level $m$ is attained by $\mathcal{G}$. Besides, up to a translation, $\mathcal{G}$ is the unique positive solution of \eqref{limitproblemR}. More precisely, $\mathcal{G}$ is given by
  \begin{equation*}
  	\mathcal{G}(x)
    =e^{\frac{N+V_\infty}{2}}e^{-\frac{|x|^2}{2}}.
  \end{equation*}
\end{lemma}
By Lemma \ref{thesamelevel}, we immediately derive that $\mathcal{G}$ is also a ground state of \eqref{limitproblem}. Namely, $E'(\mathcal{G})=0$ and $E(\mathcal{G})=m$.

By the diamagnetic inequality, $|u|\in H^1(\mathbb{R}^N,\mathbb{R})$
for every $u\in X_A$. Applying the logarithmic Sobolev inequality~\cite[Theorem~8.14]{LiebLoss2001} to $|u|$, we obtain
\begin{equation}\label{LSI}
    \int_{\mathbb{R}^N}|u|^2\log|u|^2\,dx
    \leq
    \frac{a^2}{\pi}\int_{\mathbb{R}^N}\left|\nabla |u|\right|^2\,dx
    +\left(\log|u|_2^2-N(1+\log a)\right)|u|_2^2
\end{equation}
for every $a>0$ and $u\in X_A\setminus\{0\}$.

\begin{lemma}\label{energy-comparison}
    Assume that $(A)$ and $(V)$ hold. Then $0<m_A\leq m$.
\end{lemma}
\begin{proof}
    Let $u\in\mathcal{N}_A$. By the Nehari identity, the logarithmic Sobolev inequality \eqref{LSI} with $a=\sqrt{\pi}$, and the diamagnetic inequality, we have
    \begin{align*}
        \Vert u\Vert_A^2
        &=\int_{\mathbb{R}^N}|u|^2\log|u|^2\,dx
        \leq\int_{\mathbb{R}^N}|\nabla_A u|^2\,dx+\left(\log|u|_2^2-N-\frac{N}{2}\log\pi\right)|u|_2^2.
    \end{align*}
    Since $V\geq0$, this gives
    \begin{equation*}
        0
        \leq\int_{\mathbb{R}^N}V(x)|u|^2\,dx
        \leq\left(\log|u|_2^2-N-\frac{N}{2}\log\pi\right)|u|_2^2.
    \end{equation*}
    As $u\neq0$, it follows that $|u|_2^2\geq e^N\pi^{N/2}$. Hence
    \begin{equation*}
        E_A(u)
        =\frac{1}{2}|u|_2^2
        \geq\frac{1}{2} e^N\pi^{N/2}\qquad\text{for every }u\in\mathcal{N}_A.
    \end{equation*}
    Thus $m_A>0$.
    
    To prove $m_A\leq m$, it suffices to construct a sequence $\{u_n\}\subset\mathcal{N}_A$
    such that $E_A(u_n)\to m$. Take $\{y_n\}\subset\mathbb{R}^N$
    with $|y_n|\to\infty$ and set
    \begin{equation*}
        \mathcal{G}_{y_n}=\mathcal{G}(\cdot-y_n),
        \qquad u_n=t_n\mathcal{G}_{y_n},
    \end{equation*}
    where $t_n>0$ is chosen so that $u_n\in\mathcal{N}_A$.

    Since $\mathcal{G}_{y_n}$ is real-valued, the magnetic cross
    term vanishes. Thus, by a change of variables,
    \begin{align*}
        \Vert\mathcal{G}_{y_n}\Vert_A^2
        &=\int_{\mathbb{R}^N}
        \left(
            |\nabla\mathcal{G}_{y_n}|^2
            +\left(|A(x)|^2+V(x)\right)|\mathcal{G}_{y_n}|^2
        \right)\,dx\\
        &=\int_{\mathbb{R}^N}
        \left(
            |\nabla\mathcal{G}|^2
            +\left(|A(x+y_n)|^2+V(x+y_n)\right)|\mathcal{G}|^2
        \right)\,dx.
    \end{align*}
    Since $u_n\in\mathcal{N}_A$, we have
    \begin{align*}
        0=E_A'(u_n)u_n
        &=t_n^2\Vert\mathcal{G}_{y_n}\Vert_A^2
          -t_n^2\int_{\mathbb{R}^N}
             |\mathcal{G}_{y_n}|^2
             \log\left(t_n^2|\mathcal{G}_{y_n}|^2\right)\,dx\\
        &=t_n^2\left(
            \Vert\mathcal{G}_{y_n}\Vert_A^2
            -\int_{\mathbb{R}^N}
                |\mathcal{G}|^2\log|\mathcal{G}|^2\,dx
            -|\mathcal{G}|_2^2\log t_n^2
        \right).
    \end{align*}
    On the other hand, testing the limit equation \eqref{limitproblem} with
    $\mathcal{G}$ gives
    \begin{equation*}
         \int_{\mathbb{R}^N}
            |\mathcal{G}|^2\log|\mathcal{G}|^2\,dx
        =\int_{\mathbb{R}^N}
            \left(|\nabla\mathcal{G}|^2
                   +V_\infty|\mathcal{G}|^2\right)\,dx.
    \end{equation*}
    Combining these identities, we obtain
    \begin{equation*}
         |\mathcal{G}|_2^2\log t_n^2
        =\int_{\mathbb{R}^N}
            \left(|A(x+y_n)|^2+V(x+y_n)-V_\infty\right)
            |\mathcal{G}|^2\,dx.
    \end{equation*}
    By $(A)$, $(V)$ and the dominated convergence theorem, the
    right-hand side tends to zero. Hence $\log t_n^2\to0$, and
    therefore $t_n\to1$.

    Finally, since $u_n\in\mathcal{N}_A$ and $E'(\mathcal{G})=0$,
    \begin{align*}
        E_A(u_n)
        &=E_A(u_n)-\frac{1}{2}E_A'(u_n)u_n
          =\frac{1}{2}|u_n|_2^2
        =\frac{t_n^2}{2}|\mathcal{G}|_2^2
          \to\frac{1}{2}|\mathcal{G}|_2^2
          =E(\mathcal{G})=m.
    \end{align*}
    Since $m_A\leq E_A(u_n)$ for every $n$, we conclude that
    $m_A\leq m$.
\end{proof}

\section{Isolation of the ground-state level}\label{sec:isolation}
In this section, we establish the isolation of the ground-state  level of \eqref{limitproblem} by identifying all its nontrivial solutions with energy not exceeding $2m$ as ground states.

\begin{lemma}\label{Reu}
    Let $u\in X$ be a solution of \eqref{limitproblem}. If $\operatorname{Re}u$ changes sign, then
    \begin{equation*}
        \int_{\{\operatorname{Re}u>0\}}|u|^2\,dx
        >2m\qquad\text{and}\qquad \int_{\{\operatorname{Re}u<0\}}|u|^2\,dx
        >2m.
    \end{equation*}
    In particular, $E(u)>2m$.
\end{lemma}
\begin{proof}
    Let $w=(\operatorname{Re}u)^+$. Since $0\leq w(x)\leq|\operatorname{Re}u(x)|\leq|u(x)|$, by $(H_1)$,
    \begin{equation*}
        0\leq F_1(w)\leq F_1(|u|).
    \end{equation*}
    Hence
    \begin{equation*}
        \int_{\mathbb{R}^N}F_1(w)\,dx
        \leq\int_{\mathbb{R}^N}F_1(|u|)\,dx<\infty,
    \end{equation*}
    which implies that $w\in X$. Testing \eqref{limitproblem} with $w$ taking the real part, we obtain
    \begin{equation*}
        \int_{\mathbb{R}^N}(|\nabla w|^2+V_\infty w^2)\,dx
        =\int_{\mathbb{R}^N}w^2\log|u|^2\,dx.
    \end{equation*}
    Consequently,
    \begin{align*}
        \mathcal{I}(w)
        &=\int_{\mathbb{R}^N}(|\nabla w|^2+V_\infty w^2)\,dx-\int_{\mathbb{R}^N}w^2\log w^2\,dx=\int_{\{w>0\}}w^2\log\frac{|u|^2}{w^2}\,dx.
    \end{align*}
    Using the same argument as in Lemma \ref{Nehari's properties} (d), there exists a unique $t_w>0$ such that $t_w w\in\mathcal{N}$. Moreover, it follows from $\mathcal{I}(t_ww)=0$ that
    \begin{equation*}
        \log t_w^2
        =\frac{\mathcal{I}(w)}{|w|_2^2}
        =\frac{1}{|w|_2^2}\int_{\{w>0\}}w^2\log\frac{|u|^2}{w^2}\,dx.
    \end{equation*}
    Set $\Omega_w=\{x\in\mathbb{R}^N:w(x)>0\}$ and define the measure
    \begin{equation*}
        \,d\nu(x):=\frac{w^2(x)}{|w|_2^2}\,dx\qquad\text{in }\Omega_w.
    \end{equation*}
    Since 
    \begin{equation*}
        \nu(\Omega_w)
        =\int_{\Omega_w}\,d\nu(x)
        =\frac{1}{|w|_2^2}\int_{\Omega_w}w^2(x)\,dx=1,
    \end{equation*}
    $\nu$ is a probability measure in $\Omega_w$. By the concavity of the logarithm and Jensen's inequality, we obtain
    \begin{align*}
        \log t_w^2
        &=\int_{\Omega_w}\log\frac{|u|^2}{w^2}\,d\nu
        \leq\log\left(\int_{\Omega_w}\frac{|u|^2}{w^2}\,d\nu\right)
        =\log\left(\frac{1}{|w|_2^2}\int_{{\Omega_w}}|u|^2\,dx\right).
    \end{align*}
    As a result,
    \begin{equation*}
        m\leq E(t_ww)=\frac{t_w^2}{2}|w|_2^2\leq\frac{1}{2}\int_{\{\operatorname{Re}u>0\}}|u|^2\,dx.
    \end{equation*}
    Since $\operatorname{Re}u$ changes sign, $w$ vanishes on a set of positive measure. If $E(t_ww)=m$, then $t_ww$ would be a nonnegative ground state of \eqref{limitproblemR}.
    By the strong maximum principle~\cite[Theorem~1]{Vazquez1984}, $t_ww>0$. Moreover, by Lemma \ref{limitproblem'suniquesolution}, $t_ww=\mathcal{G}(\cdot-y)$ for some $y\in\mathbb{R}^N$. Hence $w$ is strictly positive. This leads to a contradiction. Therefore,
    \begin{equation*}
        \int_{\{\operatorname{Re}u>0\}}|u|^2\,dx>2m.
    \end{equation*}
    Applying the same argument to $-u$, we obtain
        \begin{equation*}
        \int_{\{\operatorname{Re}u<0\}}|u|^2\,dx>2m.
    \end{equation*}
    Since $E'(u)=0$, it follows that
    \begin{equation*}
        E(u)
        =\frac{1}{2}|u|_2^2>2m.
    \end{equation*}
    This completes the proof.
\end{proof}

\begin{proof}[Proof of Theorem \ref{result1}]
Let $u\in X\setminus\{0\}$ be a weak solution of \eqref{limitproblem} with $E(u)\leq2m$. Since $u\in L^2(\mathbb{R}^N,\mathbb{C})$, by H\"older's inequality, we have $e^{-|x|^2}u\in L^1(\mathbb{R}^N,\mathbb{C})$. Set
\begin{equation*}
    z:=\int_{\mathbb{R}^N}e^{-|x|^2}u\,dx\in\mathbb{C}.
\end{equation*}
One can find $\theta\in\mathbb{R}$ such that
\begin{equation*}
    e^{-i\theta}z=|z|\in\mathbb{R}.
\end{equation*}
Setting $v=e^{-i\theta}u$, we obtain
\begin{equation*}
    \int_{\mathbb{R}^N}e^{-|x|^2}v\,dx=e^{-i\theta}z=|z|,
\end{equation*}
which implies that
\begin{equation*}
    \int_{\mathbb{R}^N}e^{-|x|^2}\operatorname{Im}v\,dx=0\qquad\text{and}\qquad
    \int_{\mathbb{R}^N}e^{-|x|^2}\operatorname{Re}v\,dx\geq0.
\end{equation*}
By the phase invariance of \eqref{limitproblem}, both $v$ and $-iv$ are its weak solutions with
\begin{equation*}
    E(v)=E(-iv)=E(u)\mathrel{\leq}2m.
\end{equation*}
By Lemma \ref{Reu}, neither $\operatorname{Re}v$ nor  $\operatorname{Im}v=\operatorname{Re}(-iv)$ changes sign. Since $e^{-|x|^2}>0$ in $\mathbb{R}^N$, it follows that
\begin{equation*}
    \operatorname{Im}v=0\qquad\text{and}\qquad\operatorname{Re} v\geq0\quad\text{a.e. in }\mathbb{R}^N.
\end{equation*}
Consequently, $v$ is a nontrivial nonnegative solution of \eqref{limitproblemR}. By the strong maximum principle~\cite[Theorem~1]{Vazquez1984}, we have $v>0$ in $\mathbb{R}^N$.
Moreover, Lemma \ref{limitproblem'suniquesolution} implies that $v=\mathcal{G}(\cdot-y)$ for some $y\in\mathbb{R}^N$. Therefore,
\begin{equation*}
    u=e^{i\theta}\mathcal{G}(\cdot-y),
\end{equation*}
and $E(u)=m$.
\end{proof}

\section{Global compactness results in Orlicz space}\label{sec:compactness}
Recall that a sequence $\{u_n\}\subset X_A$ is a Palais--Smale
sequence for $E_A$ at level $c\in\mathbb{R}$, or a $(\mathrm{PS})_c$ sequence,
if
\begin{equation*}
     E_A(u_n)\to c
    \qquad\text{and}\qquad
    E_A'(u_n)\to 0 \quad\text{in } X_A^*.
\end{equation*}
We say that $E_A$ satisfies the $(\mathrm{PS})_c$ condition if every
$(\mathrm{PS})_c$ sequence for $E_A$ has a strongly convergent subsequence
in $X_A$.

\begin{lemma}\label{PSbounded}
    For each $c\in\mathbb{R}$, every $(\mathrm{PS})_c$ sequence for $E_A$
    is bounded in $X_A$.
\end{lemma}
\begin{proof}
    Let $\{u_n\}\subset X_A$ be a  $(\mathrm{PS})_c$ sequence for $E_A$. Then
    \begin{equation}\label{un-estimate-L2}
        \frac{1}{2}|u_n|_2^2
        =E_A(u_n)-\frac{1}{2}E_A'(u_n)u_n
        \leq c+1+o(1)\Vert u_n\Vert_{X_A}.
    \end{equation}
    Choose $a>0$ such that $a^2/\pi\leq 1/2$.
    By the logarithmic Sobolev inequality \eqref{LSI} and the diamagnetic inequality,
    \begin{equation*}
        \int_{\mathbb{R}^N}|u_n|^2\log|u_n|^2\,dx
    \leq
    \frac{1}{2}\Vert u_n\Vert_A^2
    +\left(\log|u_n|_2^2-N(1+\log a)\right)|u_n|_2^2.
    \end{equation*}
    Using the identity
    \begin{equation*}
        2E_A(u_n)
        =\Vert u_n\Vert_A^2+|u_n|_2^2-\int_{\mathbb{R}^N}|u_n|^2\log|u_n|^2\,dx
    \end{equation*}
    and the boundedness of $\{E_A(u_n)\}$, we obtain
    \begin{equation}\label{un-estimate-A}
        \Vert u_n\Vert_A^2
        \lesssim 1+|u_n|_2^2\log(2+|u_n|_2^2).
    \end{equation}
    Fix $p\in\left(2,\min\{2l,2^*\}\right)$, where $l$ is given in \eqref{enoughcondition}. By $(H_2)$ and the continuous embedding $H_A^1(\mathbb{R}^N,\mathbb{C})\hookrightarrow L^p(\mathbb{R}^N,\mathbb{C})$,
    \begin{equation*}
        \int_{\mathbb{R}^N}F_1(|u_n|)\,dx
        \leq E_A(u_n)+\int_{\mathbb{R}^N}F_2(|u_n|)\,dx
        \lesssim 1+\Vert u_n\Vert_A^p.
    \end{equation*}
    The estimate \eqref{intergalfinite} and \eqref{un-estimate-A} then give
    \begin{equation}\label{un-estimate-XA}
        \Vert u_n\Vert_{X_A}
        \lesssim 1+\Vert u_n\Vert_A^{p/l}
        \lesssim \left(1+|u_n|_2^2\log(2+|u_n|_2^2)\right)^{p/(2l)}.
    \end{equation}
    If $|u_n|_2\to\infty$, then $p/(2l)<1$ together with \eqref{un-estimate-XA} implies that $\Vert u_n\Vert_{X_A}=o(|u_n|_2^2)$, which contradicts\eqref{un-estimate-L2}. Hence $\{u_n\}$ is bounded in $L^2(\mathbb{R}^N,\mathbb{C})$, and \eqref{un-estimate-XA} yields its boundedness in $X_A$.
\end{proof}

\begin{lemma}[{\cite[Lemma~2.3]{Ardila2016}}]\label{Brezis-Lieb}
    Let $\{u_n\}$ be a bounded sequence in $X$ such that $u_n\to u$ a.e. in $\mathbb{R}^N$. Then $u\in X$ and
    \begin{equation*}
     \int_{\mathbb{R}^N}|u_n|^2\log|u_n|^2\,dx
      -\int_{\mathbb{R}^N}|u_n-u|^2\log|u_n-u|^2\,dx
     \to\int_{\mathbb{R}^N}|u|^2\log|u|^2\,dx.
    \end{equation*}
\end{lemma}

\begin{lemma}[Global compactness]\label{globalcompactnesslemma}
Let $\{u_n\}$ be a $(\mathrm{PS})_c$ sequence for $E_A$. After passing to a
subsequence, there exist a weak solution $u^0\in X_A$ of \eqref{P}, an integer $k\geq0$, nontrivial weak solutions $u^1,\ldots,u^k\in X$ of \eqref{limitproblem}, and sequences $\{y_n^j\}\subset\R^N$, $j=1,\ldots,k$, such that
\begin{equation*}
     |y_n^j|\to\infty,\qquad |y_n^i-y_n^j|\to\infty\quad(i\neq j),
\end{equation*}
and
\begin{equation}\label{splitting}
 u_n=u^0+\sum_{j=1}^{k} u^j(\cdot-y_n^j)+o_{X_A}(1),\qquad
 c=E_A(u^0)+\sum_{j=1}^k E(u^j).
\end{equation}
\end{lemma}
\begin{proof}
    Since $A$ is bounded and $\|\cdot\|_A$ is equivalent to the standard magnetic Sobolev norm, $X_A$ and $X$ coincide with equivalent norms.
    By Lemma \ref{PSbounded}, $\{u_n\}$ is bounded in $X_A$. Passing to a subsequence, we have
    \begin{equation*}
        u_n\rightharpoonup u^0\quad\text{in }X_A,\qquad 
        u_n\to u^0\quad\text{in }L_{\operatorname{loc}}^2(\mathbb{R}^N,\mathbb{C})\quad\text{and a.e. in }\mathbb{R}^N.
    \end{equation*}
    For any measurable $D\subset B_R$,
    the bound $\left|z\log|z|^2\right|\lesssim 1+|z|^{3/2}$ and H\"older's inequality give
    \begin{equation*}
        \int_{D}\left|u_n\log|u_n|^2\right|\,dx
      \lesssim |D|+|D|^{1/4}\Vert u_n\Vert_{L^2(B_R)}^{3/2}.
    \end{equation*}
    Since $\{u_n\}$ is bounded in $L^2(B_R,\mathbb{C})$, the right-hand side tends to zero uniformly in $n$ as $|D|\to0$. Since $u_n\log|u_n|^2\to u^0\log|u^0|^2$ a.e. in $\mathbb{R}^N$, Vitali’s theorem yields
    \begin{equation*}
        u_n\log|u_n|^2\to u^0\log|u^0|^2\quad\text{in }L^1_{\operatorname{loc}}(\mathbb R^N,\mathbb{C}).
    \end{equation*}
     Passing to the limit in $E_A'(u_n)\varphi=o(1)$ for $\varphi\in C_c^\infty(\mathbb{R}^N,\mathbb{C})$, we obtain $ E_A'(u^0)\varphi=0$.
     Thus $u^0$ is a weak solution of \eqref{P}. By Theorem \ref{result2}, $u^0\log|u^0|^2\in L^2(\mathbb{R}^N,\mathbb{C})$. The density of $C_c^\infty(\mathbb{R}^N,\mathbb{C})$ in $H_A^1(\mathbb{R}^N,\mathbb{C})$ then extends the weak formulation to every test function in $H_A^1(\mathbb{R}^N,\mathbb{C})$. In particular,
     $E_A'(u^0)=0$ in $X_A^*$.

    Set $r_n^0=u_n-u^0$. 
    Arguing as in~\cite[proof of Lemma~3.2]{GLMW2026}
    for the quadratic terms and applying Lemma \ref{Brezis-Lieb}, we obtain
   \begin{align*}
    |u_n|_2^2 &= |u^0|_2^2+|r_n^0|_2^2+o(1),\\
    E_A(u_n) &= E_A(u^0)+E(r_n^0)+o(1).
   \end{align*}
    Starting with $r_n^0=u_n-u^0$, we proceed inductively. If the remainder $r_n^{j-1}$ satisfies
    \begin{equation*}
        \sup_{y\in\mathbb{R}^N}\int_{B_1(y)}|r_n^{j-1}|^2\,dx
        \not\to0.
    \end{equation*}
    then, after passing to a subsequence, we can choose $y_n^j\in\mathbb{R}^N$ such that
    \begin{equation*}
        \liminf_{n\to\infty}\int_{B_1(y_n^j)}|r_n^{j-1}|^2\,dx
        >0.
    \end{equation*}
    If $|y_n^j-y_n^i|\leq R$ along a subsequence for some $0\leq i<j$, where $y_n^0=0$, then
    \begin{equation*}
        \int_{B_1(y_n^j)}|r_n^{j-1}|^2\,dx
        \leq\int_{B_{R+1}}|r_n^{j-1}(x+y_n^i)|^2\,dx
        \to0,
    \end{equation*}
    a contradiction. Hence
    \begin{equation}\label{yni}
        |y_n^j|\to\infty,\qquad |y_n^j-y_n^i|\to\infty\qquad\text{for every }1\leq i<j.
    \end{equation}
    Since $\{r_n^{j-1}(\cdot+y_n^j)\}$ is bounded in $X$, after passing to a subsequence we have
    \begin{equation*}
        r_n^{j-1}(\cdot+y_n^j)\rightharpoonup u^j\quad\text{in }X,\qquad
        r_n^{j-1}(\cdot+y_n^j)\to u^j\quad\text{in }L_{\operatorname{loc}}^2(\mathbb{R}^N,\mathbb{C})\quad\text{and a.e. in }\mathbb{R}^N.
    \end{equation*}
    As a result,
    \begin{equation*}
        \int_{B_1}|u^j|^2\,dx
        =\lim_{n\to\infty}\int_{B_1(y_n^j)}|r_n^{j-1}|^2\,dx
        >0.
    \end{equation*}
    In the translated coordinates,
    \begin{equation*}
     u_n(\cdot+y_n^j)
     =r_n^{j-1}(\cdot+y_n^j)+u^0(\cdot+y_n^j)
     +\sum_{i=1}^{j-1}u^i(\cdot+y_n^j-y_n^i).
    \end{equation*}
    It follows from \eqref{yni} that 
    \begin{equation*}
        u_n(\cdot+y_n^j)\rightharpoonup u^j\quad\text{in }X,\qquad
        u_n(\cdot+y_n^j)\to u^j\quad\text{in }L_{\operatorname{loc}}^2(\mathbb{R}^N,\mathbb{C}).
    \end{equation*}
    For every $\varphi\in C_c^\infty(\mathbb{R}^N,\mathbb{C})$, the translated test functions $\varphi(\cdot-y_n^j)$ are uniformly bounded in $X_A$. Hence
    \begin{equation*}
     E_A'(u_n)\varphi(\cdot-y_n^j)=o(1).
    \end{equation*}
    After changing variables, we have
   \begin{equation*}
    A(\cdot+y_n^j)\to0,\qquad
    V(\cdot+y_n^j)\to V_\infty
    \quad\text{in }L^\infty(\operatorname{supp}\varphi).
    \end{equation*}
     We pass to the limit as above and obtain
    \begin{equation*}
      E'(u^j)=0,\qquad 
      \frac{1}{2}|u^j|_2^2=E(u^j)\geq m.
    \end{equation*}
    Define $r_n^j=r_n^{j-1}-u^j(\cdot-y_n^j)$.
    Then $r_n^j(\cdot+y_n^j)\to0$ in $L_{\operatorname{loc}}^2(\mathbb{R}^N,\mathbb{C})$. For $0\leq i<j$, the induction hypothesis and the separation of the centers give $r_n^j(\cdot+y_n^i)\to0$ in $L_{\operatorname{loc}}^2(\mathbb{R}^N,\mathbb{C})$.
    Arguing as above, we have
    \begin{align*}
    |r_n^{j-1}|_2^2&=|u^j|_2^2+|r_n^j|_2^2+o(1),\\
     E(r_n^{j-1})&=E(u^j)+E(r_n^j)+o(1).
    \end{align*}
    If $j$ profiles have been extracted, the $L^2$ splitting gives
    \begin{equation*}
        2c
        =\lim_{n\to\infty}|u_n|_2^2
        \geq\sum_{i=1}^j|u^i|_2^2
        \geq 2jm.
    \end{equation*}
    Since $m>0$, there is a finite $k\geq0$ such that
    \begin{equation*}
        \sup_{y\in\mathbb{R}^N}\int_{B_1(y)}|r_n^k|^2\,dx\to0.
    \end{equation*}
    By Lions’ vanishing lemma, $r_n^k\to0$ in $L^p(\mathbb{R}^N,\mathbb{C})$ for every $2<p<2^*$.
    Combining the preceding splittings yields
    \begin{align*}
     E_A(u_n)&=E_A(u^0)+\sum_{j=1}^kE(u^j)+E(r_n^k)+o(1),\\
    |u_n|_2^2&=|u^0|_2^2+\sum_{j=1}^k|u^j|_2^2+|r_n^k|_2^2+o(1).
    \end{align*}
    Using $E_A(u^0)=1/2|u^0|_2^2$, $E(u^j)=1/2|u^j|_2^2$, and $E_A(u_n)-1/2|u_n|_2^2=o(1)$, we obtain
    \begin{equation*}
        E(r_n^k)-\frac{1}{2}|r_n^k|_2^2=o(1).
    \end{equation*}
    Therefore, by $(H_2)$ and the strong $L^p$ convergence,
     \begin{align*}
      \frac{1}{2}\Vert r_n^k\Vert^2+\int_{\mathbb{R}^N}F_1(|r_n^k|)\,dx
       &=E(r_n^k)-\frac{1}{2}|r_n^k|_2^2
       +\int_{\mathbb{R}^N}F_2(|r_n^k|)\,dx
       =o(1).
     \end{align*}
      Hence $r_n^k\to0$ in $X$ and therefore in $X_A$. Moreover,
     \begin{equation*}
         u_n=u^0+\sum_{j=1}^k u^j(\cdot-y_n^j)+o_{X_A}(1),
         \qquad
         c=E_A(u^0)+\sum_{j=1}^k E(u^j).
     \end{equation*}
     This completes the proof.
\end{proof}

\begin{corollary}\label{compact-interval1}
    The functional $E_A$ satisfies the $(\mathrm{PS})_c$ condition for every $c\in(0,m)$.
\end{corollary}
\begin{proof}
    Let $\{u_n\}\subset X_A$ be a $(\mathrm{PS})_c$ sequence for $E_A$.
    By Lemma \ref{globalcompactnesslemma}, after passing to a
    subsequence, we have
    \begin{equation*}
        c
        =E_A(u^0)+\sum_{j=1}^k E(u^j)
        \geq km,
    \end{equation*}
    since $E_A(u^0)=1/2|u^0|_2^2\geq0$ and $E(u^j)\geq m$
    for every $j=1,\ldots,k$. As $c<m$, we obtain $k=0$.
    Hence the decomposition in Lemma \ref{globalcompactnesslemma}
    gives $u_n\to u^0$ in $X_A$.
\end{proof}

\begin{corollary}\label{compact-interval2}
    The functional $E_A$ satisfies the $(\mathrm{PS})_c$ condition for every $c\in(m,m+m_A)$.
\end{corollary}
\begin{proof}
    Let $\{u_n\}\subset X_A$ be a $(\mathrm{PS})_c$ sequence for $E_A$.
    By Lemma \ref{globalcompactnesslemma}, after passing to a subsequence, we have
    \begin{equation*}
         km
         \leq E_A(u^0)+\sum_{j=1}^k E(u^j)
         =c<m+m_A\leq 2m.
    \end{equation*}
    Thus $k\leq1$. If $k=1$ and $u^0\neq0$, then
    \begin{equation*}
        c=E_A(u^0)+E(u^1)\geq m_A+m,
    \end{equation*}
    a contradiction. Hence, if $k=1$, then $u^0=0$ and $E(u^1)=c<2m$. By Theorem \ref{result1}, $E(u^1)=m$, which contradicts $c>m$. Therefore, $k=0$, and the decomposition in Lemma \ref{globalcompactnesslemma} gives $u_n\to u^0$ in $X_A$.
\end{proof}

\section{Existence of bound states}\label{sec:high}
\subsection{Existence under the upper bound on the potentials}
We first give a consequence of Ekeland’s variational principle that will also be used in the ground-state problem.
\begin{lemma}\label{Ekeland}
    Let $\{v_n\}\subset\mathcal{N}_A$ be a minimizing sequence for $E_A$. Then there exists a $(\mathrm{PS})_{m_A}$ sequence $\{u_n\}\subset\mathcal{N}_A$ for $E_A$ such that $\Vert u_n-v_n\Vert_{X_A}\to0$.
\end{lemma}
\begin{proof}
    Since $\mathcal{N}_A$ is a closed $C^1$ submanifold of $X_A$, Ekeland's variational principle~\cite{Ekeland1974} gives a minimizing sequence $\{u_n\}\subset\mathcal{N}_A$ and a sequence $\{\lambda_n\}\subset\mathbb{R}$ such that
 \begin{equation}\label{Ekeland1}
     E_A(u_n)
     \to m_A,
     \qquad 
     E_A'(u_n)-\lambda_n\mathcal{I}_A'(u_n)
     =o_{X_A^*}(1),
     \qquad
     \Vert u_n-v_n\Vert_{X_A}\to0.
 \end{equation}
 Since $u_n\in\mathcal{N}_A$, we have $|u_n|_2^2=2E_A(u_n)\to 2m_A$. Applying the logarithmic Sobolev inequality \eqref{LSI} with $a^2/\pi<1/2$ and using the diamagnetic inequality, we obtain
 \begin{equation*}
     \Vert u_n\Vert_A^2
     =\int_{\mathbb{R}^N}|u_n|^2\log|u_n|^2\,dx
     \leq\frac{1}{2}\Vert u_n\Vert_A^2+C.
 \end{equation*}
 Thus $\{u_n\}$ is bounded in $H_A^1(\mathbb{R}^N,\mathbb{C})$. Moreover, by $(H_2)$ and the Sobolev embedding,
 \begin{equation*}
     \int_{\mathbb{R}^N}F_1(|u_n|)\,dx
     \leq E_A(u_n)+\int_{\mathbb{R}^N}F_2(|u_n|)\,dx
     \lesssim 1.
 \end{equation*}
 Hence $\{u_n\}$ is bounded in $X_A$.
 The identity $\mathcal{I}_A(u)=2E_A(u)-|u|_2^2$ yields
 \begin{equation*}
     \mathcal{I}_A'(u_n)u_n=-2|u_n|_2^2.
 \end{equation*}
 By \eqref{Ekeland1},
 \begin{equation*}
     \lambda_n\mathcal{I}_A'(u_n)u_n
     =-2\lambda_n|u_n|_2^2=o(1).
 \end{equation*}
 Since $|u_n|_2^2\to 2m_A>0$, it follows that $\lambda_n\to0$. By \eqref{Ekeland1},
 \begin{align*}
     (1-2\lambda_n)E_A'(u_n)v+2\lambda_n\operatorname{Re}\int_{\mathbb{R}^N}u_n\overline{v}\,dx
     =E_A'(u_n)v-\lambda_n\mathcal{I}_A'(u_n)v =o(1), \quad\text{for every }v\in X_A.
 \end{align*}
  As $\{u_n\}$ is bounded in $L^2(\mathbb{R}^N,\mathbb{C})$, this gives $E_A'(u_n)\to0$ in $X_A^*$. Hence $\{u_n\}$ is a
  $(\mathrm{PS})_{m_A}$ sequence for $E_A$.
\end{proof}

Following~\cite{CP2003}, we define the barycenter of
$u\in L^2(\R^N,\C)\setminus\{0\}$. We first set
\[
\mu(u)(x):=\frac{1}{|B_1|}\int_{B_1(x)}|u(z)|\,dz,
\qquad x\in\R^N .
\]
The continuity of translations in $L^2$ implies that $\mu(u)$ is
continuous. Moreover, by the Cauchy--Schwarz inequality,
\[
0\leq\mu(u)(x)\lesssim
\left(\int_{B_1(x)}|u(z)|^2\,dz\right)^{1/2}
\to 0 \qquad\text{as } |x|\to\infty .
\]
Since $u\ne0$, $\mu(u)$ attains a positive maximum. Hence the function
\[
\hat u(x):=\left[\mu(u)(x)-\frac12\max_{z\in\R^N}\mu(u)(z)\right]^+
\]
is continuous, nonnegative, compactly supported and not identically zero.
We can therefore define the barycenter of $u$ by
\[
\beta(u):=\frac{1}{|\hat u|_1}\int_{\R^N}x\hat u(x)\dx ,
\qquad |\hat u|_1=\int_{\R^N}\hat u(x)\dx .
\]

The construction depends only on $|u|$. If $u_n\to u\ne0$ in $L^2$,
the estimate $|\mu(u_n)-\mu(u)|_\infty\lesssim |u_n-u|_2$
implies that $\widehat{u_n}\to\hat u$ uniformly with supports in a
common compact set. Hence $\beta(u_n)\to\beta(u)$.
We recall the following facts, see~\cite{ACR2008}.

\begin{lemma}\label{barycenterproperty}
	$\beta$ satisfies the following properties.
	\begin{enumerate}
		\item If $u$ is a radial function, then $\beta(u)=0$.
		\item For any $t\in\C\setminus\{0\}$ and $u\in L^2(\R^N,\C)\setminus\{0\}$, $\beta(tu)=\beta(u)$.
		\item For any $y\in\R^N$ and $u_y=u(\cdot-y)$, $\beta(u_y)=\beta(u)+y$.
	\end{enumerate}
\end{lemma}

For $u\in X_A\setminus\{0\}$, let $t_u$ be as in \eqref{max}.
The formula for $\psi_A'$ in the proof of
Lemma~\ref{Nehari's properties}\textup{(d)} gives the $C^1$ Nehari projection
\[
 \PP_A(u):=t_u u,\qquad
 t_u=\exp\!\left(\frac{\mathcal I_A(u)}{2|u|_2^2}\right).
\]
Set
\begin{equation}\label{bdef}
	S=\{u\in\NA\mid\beta(u)=0\},\qquad b=\inf_{u\in S}E_A(u).
\end{equation}
By the continuity of $\beta$ and Lemma~\ref{Nehari's properties}\textup{(b)},
$S$ is closed in $X_A$. It contains $\PP_A(\Ga)$ by Lemma~\ref{barycenterproperty}.

\begin{lemma}\label{barygap}
	Suppose that $m_A$ is not attained. Then $m_A=m$ and
	$|\beta(v_n)|\to\infty$ for every minimizing sequence
	$\{v_n\}\subset\NA$ for $m_A$. In particular, $b>m$.
\end{lemma}
\begin{proof}
    Let $\{v_n\}\subset\mathcal{N}_A$ be a minimizing sequence for $m_A$.
	By Lemma \ref{Ekeland}, there exists a $(\mathrm{PS})_{m_A}$ sequence $\{u_n\}\subset\mathcal{N}_A$ for $E_A$ such that $\Vert u_n-v_n\Vert_{X_A}\to0$.
	Apply Lemma~\ref{globalcompactnesslemma} to any subsequence of $\{u_n\}$.
	Passing to a further subsequence, we obtain by \eqref{splitting} and
	Lemma~\ref{energy-comparison}
	\[
	0<m_A=E_A(u^0)+\sum_{j=1}^k E(u^j)\geq E_A(u^0)+km,\qquad m_A\leq m.
	\]
	If $u^0\ne0$, then $u^0\in\NA$ and $E_A(u^0)=m_A$, a contradiction.
	Thus $u^0=0$. Since $m_A>0$, we have $k\geq1$, so $k=1$ and $m_A=m$.
	Setting $y_n=y_n^1$ and using $\norm{u_n-v_n}_{X_A}\to0$ in
	\eqref{splitting}, we obtain
	\[
	|y_n|\to\infty,\qquad v_n(\cdot+y_n)\to u^1\ne0\quad\text{in }L^2 .
	\]
	By continuity and Lemma~\ref{barycenterproperty}\textup{(c)},
	\[
	\beta(v_n)-y_n=\beta(v_n(\cdot+y_n))\to\beta(u^1),
	\]
	so $|\beta(v_n)|\to\infty$ along this further subsequence.
	Since the initial subsequence was arbitrary, the same holds for the full sequence.
	Finally, $b\geq m_A=m$. Equality would give a minimizing sequence for
	$m_A$ with zero barycenter, a contradiction.
\end{proof}

For $y\in\R^N$, set $\Ga_y=\Ga(\cdot-y)$ and $t_y:=t_{\Ga_y}$.
Define $\Psi:\R^N\to\NA$ by
\[
\Psi(y):=\PP_A(\Ga_y)=t_y\Ga_y .
\]
Define
\begin{equation}\label{trial}
	D(y)=\pi^{-N/2}\int_{\R^N}\left(|A(x)|^2+V(x)-V_\infty\right)e^{-|x-y|^2}\dx .
\end{equation}

\begin{lemma}\label{beta1}
	The map $\Psi$ is continuous and
	\begin{equation}\label{ty}
		\beta(\Psi(y))=y,\qquad t_y=e^{D(y)/2},\qquad
		E_A(\Psi(y))=m\,e^{D(y)} .
	\end{equation}
	In particular, $E_A(\Psi(y))\to m$ as $|y|\to\infty$ and
	$m_A\leq m$. Under \textup{(\ref*{M1})},
	\begin{equation}\label{beta3}
		\sup_{y\in\R^N}E_A(\Psi(y))<2m .
	\end{equation}
\end{lemma}
\begin{proof}
	Since $\Ga$ is radial, Lemma~\ref{barycenterproperty} gives
	\[
	\beta(\Psi(y))=\beta(t_y\Ga_y)=\beta(\Ga_y)=\beta(\Ga)+y=y .
	\]
	By Lemma~\ref{limitproblem'suniquesolution}, $\Ga_y$ is real and
	$\mathcal I(\Ga_y)=0$. Hence the formula for $t_{\Ga_y}$ and \eqref{trial} give
	\[
	|\Ga_y|_2^2\log t_y^2=\mathcal I_A(\Ga_y)
	=\int_{\R^N}\left(|A(x)|^2+V(x)-V_\infty\right)\Ga_y^2\dx
	=|\Ga_y|_2^2D(y).
	\]
	It follows that $t_y=e^{D(y)/2}$ and $E_A(\Psi(y))=mt_y^2=m\,e^{D(y)}$.

	By the $\Delta_2$-condition in Lemma~\ref{Delta2}, the map $y\mapsto\Ga_y$
	is continuous in $X$. Since $A$ and $V$ are bounded, the triangle
	inequality gives, for every $u\in X$,
	\[
	\norm{u}_{X_A}
	\leq |\nabla u|_2+\left(|A|_\infty+|V|_\infty^{1/2}\right)|u|_2
	+\norm{u}_{F_1}
	\lesssim\norm{u}_X.
	\]
	Thus $X\hookrightarrow X_A$, so $y\mapsto\Ga_y$ is also continuous in $X_A$.
	Since $\PP_A$ is continuous, so is $\Psi$.

	As in the proof of Lemma~\ref{energy-comparison}, we obtain
	\[
	m_A\leq E_A(\Psi(y))\to m\qquad\text{as }|y|\to\infty.
	\]
	Under \textup{(\ref*{M1})}, $|A|^2+V-V_\infty\leq\log 2$ a.e. in $\R^N$, with strict inequality
	outside a large ball. Since the normalized Gaussian in \eqref{trial} is
	positive, $D(y)<\log 2$ and hence $E_A(\Psi(y))<2m$ for every $y$.
	As $E_A\circ\Psi$ is continuous and tends to $m$ at infinity, \eqref{beta3} follows.
\end{proof}

We use the following minimax principle due to Willem~\cite[Theorem~2.9]{Willem1996}.

\begin{proposition}[General minimax principle]\label{prop:general-minimax}
	Let $Y$ be a real Banach space, $M$ a metric space and $M_0$ a closed
	subset of $M$. Given $\Gamma_0\subset C(M_0,Y)$, set
	\[
	\Gamma=\{\gamma\in C(M,Y)\mid \gamma|_{M_0}\in\Gamma_0\}.
	\]
	Suppose that $\varphi\in C^1(Y,\R)$ satisfies
	\[
	a:=\sup_{\gamma_0\in\Gamma_0}\sup_{z\in M_0}(\varphi\circ\gamma_0)(z)
	<c:=\inf_{\gamma\in\Gamma}\sup_{z\in M}(\varphi\circ\gamma)(z)<\infty.
	\]
	Then there exists a sequence $\{u_n\}\subset Y$ such that
	\[
	\varphi(u_n)\to c,\qquad \varphi'(u_n)\to0\quad\text{in }Y^*.
	\]
	In particular, if $\varphi$ satisfies the $(\mathrm{PS})_c$ condition,
	then $c$ is a critical value of $\varphi$.
\end{proposition}

\begin{proof}[Proof of Theorem \ref{result3}]
	By Lemma~\ref{beta1}, $m_A\leq m$. If $m_A$ is attained,
	Lemma~\ref{Nehari's properties}\textup{(c)} yields a ground state of \eqref{P}.
	Suppose now that $m_A$ is not attained. By Lemma~\ref{barygap},
	we have $m_A=m<b$. Since $\beta(\Psi(0))=0$
	by \eqref{ty}, it follows from \eqref{bdef} and \eqref{beta3} that
	\[
	b\leq E_A(\Psi(0))\leq L:=\sup_{y\in\R^N}E_A(\Psi(y))<2m.
	\]
	Since $E_A(\Psi(y))\to m$ as $|y|\to\infty$ by Lemma~\ref{beta1},
	we can choose $R>0$ such that
	\[
	\max_{|y|=R}E_A(\Psi(y))<b.
	\]

	For $u\in\NA$ and $t>0$, the identity $|u|_2^2=2E_A(u)$ gives
	\[
	E_A(tu)=t^2\left(E_A(u)-\tfrac12|u|_2^2\log t^2\right)
	=g(t)E_A(u),\qquad g(t):=t^2(1-\log t^2).
	\]
	We have $\max_{t>0}g(t)=g(1)=1$ and $g(\sqrt e)=0$.
	Since $g(t)\to0$ as $t\to0^+$ and $0<b\leq L<2m$, we may choose
	$s\in(0,1)$ sufficiently small that $g(s)L<b$. Set
	\[
	Q=\overline{B_R(0)}\times[s,\sqrt e],\qquad
	\gamma_0:Q\to X_A,\qquad \gamma_0(y,t)=t\Psi(y).
	\]
	The map $\gamma_0$ is continuous by Lemma~\ref{beta1}.
	Since $\Psi(y)\in\NA$, Lemma~\ref{Nehari's properties}\textup{(d)}
	and the choice of $R$ yield
	\[
	E_A(t\Psi(y))\leq E_A(\Psi(y))<b
	\qquad\text{for } |y|=R,\quad t\in[s,\sqrt e].
	\]
	Moreover, by the choice of $s$ and the identity $g(\sqrt e)=0$,
	\[
	E_A(s\Psi(y))=g(s)E_A(\Psi(y))\leq g(s)L<b,\qquad
	E_A(\sqrt e\,\Psi(y))=0
	\]
	for every $y\in\overline{B_R(0)}$. Consequently,
	\[
	a:=\max_{\partial Q}(E_A\circ\gamma_0)<b,\qquad
	\max_Q(E_A\circ\gamma_0)\leq L<2m.
	\]
	Define
	\[
	\Gamma=\{\gamma\in C(Q,X_A)\mid
	\gamma|_{\partial Q}=\gamma_0|_{\partial Q}\},\qquad
	c=\inf_{\gamma\in\Gamma}\max_Q(E_A\circ\gamma).
	\]
	We claim that $\gamma(Q)\cap S\ne\varnothing$ for every $\gamma\in\Gamma$.
	Set $r(0)=0$ and $r(u)=1/t_u$ for $u\ne0$, where $t_u$ is projection number as in
	\eqref{max}. Since $\PP_A(u)\in\NA$ for $u\ne0$,
	\[
	m_A\leq E_A(\PP_A(u))=\tfrac12 t_u^2|u|_2^2,\qquad
	0<r(u)\leq\frac{|u|_2}{\sqrt{2m_A}}\lesssim\norm{u}_{X_A}.
	\]
	Since $m_A>0$ by Lemma~\ref{energy-comparison} and $X_A\hookrightarrow L^2(\R^N,\C)$,
	the above estimate gives $r(u)\to0=r(0)$ as $u\to0$ in $X_A$.
	The explicit formula for $t_u$ shows that $r$ is continuous on
	$X_A\setminus\{0\}$. Hence, $r\in C(X_A,\R)$.
	By Lemma~\ref{Nehari's properties}\textup{(d)}, $r(u)=1$ if and only if
	$u\in\NA$, and $r(t\Psi(y))=t$ for $t>0$.

	As $\beta$ is defined only for nonzero functions, choose a continuous
	function $\theta:[0,\infty)\to[0,1]$ with $\theta=0$ on $[0,s/2]$
	and $\theta=1$ on $[s,\infty)$. Define $\mathcal H:X_A\to\R^{N+1}$ by
	\[
	\mathcal H(u)=
	\begin{cases}
	\left(\theta(r(u))\beta(u),r(u)-1\right),&u\ne0,\\
	(0,-1),&u=0.
	\end{cases}
	\]
	The first component of $\mathcal H$ vanishes in a neighborhood of 0. Hence
	$\mathcal H$ is continuous and $\mathcal H^{-1}(0)=S$.
	For $\gamma\in\Gamma$, Lemma~\ref{barycenterproperty}\textup{(b)}
	and \eqref{ty} give
	\[
	(\mathcal H\circ\gamma)(y,t)
	=(\mathcal H\circ\gamma_0)(y,t)=(y,t-1)
	\qquad\text{for }(y,t)\in\partial Q.
	\]
	Since $(0,1)\in\operatorname{int}Q$, the Brouwer degree satisfies
	\[
	\deg(\mathcal H\circ\gamma,\operatorname{int}Q,0)
	=\deg(\id-(0,1),\operatorname{int}Q,0)=\deg(\id,\operatorname{int}Q,(0,1))=1,
	\]
	which proves the claim.

	By \eqref{bdef}, $\max_Q(E_A\circ\gamma)\geq b$ for every $\gamma\in\Gamma$.
	Since $\gamma_0\in\Gamma$, we obtain
	\[
	a<b\leq c\leq L<2m.
	\]
	By Lemma~\ref{J'sC^1} and the definition of $E_A$, we have
	$E_A\in C^1(X_A,\R)$. We apply Proposition~\ref{prop:general-minimax}
	with $Y=X_A$, $\varphi=E_A$, $M=Q$, $M_0=\partial Q$ and
	$\Gamma_0=\{\gamma_0|_{\partial Q}\}$ to obtain a $(\mathrm{PS})_c$
	sequence for $E_A$. Since $m<c<2m=m+m_A$, Corollary~\ref{compact-interval2} gives
	the $(\mathrm{PS})_c$ condition. Hence, $c$ is a critical value of $E_A$,
	and \eqref{P} has a high energy solution.
\end{proof}

\subsection{Existence of a ground state}
\begin{lemma}\label{ma<m}
    Assume that $(A)$, $(V)$ and \textup{(\ref*{M2})} hold. Then $m_A<m$.
\end{lemma}
\begin{proof}
    Set $W(x)=|A(x)|^2+V(x)-V_\infty$. For each $y\in\mathbb{R}^N$, let $t_y>0$ be such that $t_y\mathcal{G}(\cdot-y)\in\mathcal{N}_A$.
    As in the proof of Lemma \ref{energy-comparison}, we have
    \begin{align*}
        \log t_y^2
        &=\frac{1}{|\mathcal{G}|_2^2}\int_{\mathbb{R}^N}W(x)|\mathcal{G}(x-y)|^2\,dx
         =\pi^{-N/2}\int_{\R^N}W(x)e^{-|x-y|^2}\,dx
    \end{align*}
    and
    \begin{equation*}
    	      E_A\left(t_y\mathcal{G}(\cdot-y)\right)=t_y^2m.
    \end{equation*}
    By \textup{(\ref*{M2})}, there exists $\eta>0$ such that
    $\{x\in\R^N:|x|>R,\ W(x)\leq-\eta\}$ has positive measure.
    Let $x_0$ be a density point of this set and define
    \begin{equation*}
        e=\frac{x_0}{|x_0|},
        \qquad \delta=\frac{|x_0|-R}{2},
        \qquad K=B_\delta(x_0)\cap\{x\in\R^N:W(x)\leq-\eta\}.
    \end{equation*}
    Then $|K|>0$ and 
    \begin{align*}
        x\cdot e&
        =x_0\cdot e+(x-x_0)\cdot e\\
        &\geq|x_0|-|x-x_0|\\
        &\geq|x_0|-\delta=\delta+R\qquad\text{for every }x\in K.
    \end{align*}
    Since $W\leq0$ a.e. in $\R^N\setminus B_R$, for every $s>0$ we obtain
    \begin{align*}
        \pi^{N/2}e^{s^2}\log t_{se}^2
        &=\int_{\mathbb{R}^N}W(x)e^{2s x\cdot e-|x|^2}\,dx\\
        &\leq e^{2Rs}\int_{B_R}W^+(x)e^{-|x|^2}\,dx
        -\eta e^{2(R+\delta)s}\int_{K} e^{-|x|^2}\,dx.
    \end{align*}
    Since $\delta>0$ and $|K|>0$, the right-hand side is negative
    for all sufficiently large $s$. Thus $t_{se}<1$, and hence
    \begin{equation*}
        m_A
        \leq E_A\left(t_{se}\mathcal{G}(\cdot-se)\right)
        =t_{se}^2m
        <m,
    \end{equation*}
    which completes the proof.
\end{proof}

\begin{proof}[Proof of Theorem \ref{result4}]
  By Lemmas \ref{energy-comparison} and \ref{ma<m}, $0<m_A<m$. Applying Lemma \ref{Ekeland} to a minimizing sequence gives a $(\mathrm{PS})_{m_A}$ sequence for $E_A$. By Corollary \ref{compact-interval1} it has a subsequence converging in $X_A$ to a critical point $u$ with $E_A(u)=m_A$. Hence $u$ is a ground state of \eqref{P}.
\end{proof}

\subsection{Nonexistence and excited states}
\begin{proof}[Proof of Theorem \ref{result5}]
	For $u\in\NA$, we have $|u|\in X$. By \eqref{diamagnetic} and \textup{(\ref*{M3})},
	\[
	\mathcal I(|u|)\leq\mathcal I_A(u)-\int_{\R^N}(V-V_\infty)|u|^2\dx
	=-\int_{\R^N}(V-V_\infty)|u|^2\dx\leq0 .
	\]
	By Lemma~\ref{Nehari's properties}\textup{(d)} with $A=0$ and $V=V_\infty$,
	\[
	s|u|\in\mathcal N,\qquad
	s=\exp\!\left(\frac{\mathcal I(|u|)}{2|u|_2^2}\right)\leq1 .
	\]
	Thus $m\leq E(s|u|)=s^2|u|_2^2/2\leq E_A(u)$.
	Taking the infimum over $u\in\NA$, we obtain $m\leq m_A$.
	Together with Lemma~\ref{energy-comparison}, this yields $m_A=m$.
	If $E_A(u)=m$, then $s=1$, so $\mathcal I(|u|)=0$ and
	$\int_{\R^N}(V-V_\infty)|u|^2\dx=0$. Moreover, $|u|$ minimizes $E$ on $\mathcal N$.
	By Lemma~\ref{Nehari's properties}\textup{(c)} for the limit problem,
	$E'(|u|)=0$. Theorem~\ref{result1} yields $|u|=\Ga_y>0$ for some $y\in\R^N$,
	which contradicts the vanishing of the integral under \textup{(\ref*{M3})}. Hence, $m_A$ is not attained.
\end{proof}

\begin{proof}[Proof of Corollary \ref{result6}]
The assumptions imply both \textup{(\ref*{M1})} and \textup{(\ref*{M3})}. Theorem \ref{result5} excludes a ground state, and Theorem \ref{result3} gives the excited state.
\end{proof}

	\par\bigskip
\noindent{\bf Acknowledgments.}  This work is supported by the National Natural Science Foundation of China (Grant No. 12571120, 12271508),  and Scientific Research Project of Education Department of Jilin Province (Grant No. JJKH20261620KJ).

\par\smallskip
\noindent{\bf Data availability.}	The manuscript has no associated data.

\par\smallskip
\noindent{\bf Conflict of interest.} The authors declare no conflict of interest.

\par\smallskip
\noindent{\bf AI assistance statement.}
The authors used ChatGPT by OpenAI to assist with the final review, language editing, and checking of mathematical arguments developed by the authors.
The authors take full responsibility for the mathematical correctness, accuracy of references, and final content of the manuscript.

\end{document}